\ifdefined\pdfoutput
  \pdfoutput=1
\fi

\documentclass[12pt,a4paper]{amsart}

\usepackage{iftex}
\ifPDFTeX
  \usepackage[T1]{fontenc}
  \usepackage{lmodern}
\else
  \usepackage{fontspec}
\fi

\usepackage[english]{babel}
\usepackage{microtype}

\usepackage[margin=25mm]{geometry}
\usepackage{setspace}
\usepackage{amsmath,amssymb,amsthm}
\usepackage{tikz}
\usetikzlibrary{arrows.meta}

\usepackage[margin=25mm]{geometry}
\usepackage{setspace}
\makeatletter

\renewcommand{\section}{%
  \@startsection{section}{1}%
    \z@{.7\linespacing\@plus\linespacing}{.5\linespacing}%
    {\normalfont\large\bfseries\centering}}

\renewcommand{\subsection}{%
  \@startsection{subsection}{2}%
    \z@{.5\linespacing\@plus.7\linespacing}{-.5em}%
    {\normalfont\normalsize\bfseries}}
\makeatother

\renewcommand{\subsubsection}{%
  \@startsection{subsubsection}{3}%
    \z@{.5\linespacing\@plus.5\linespacing}{.3\linespacing}%
    {\normalfont\normalsize\itshape\raggedright}}

\makeatother

\numberwithin{equation}{section}

\theoremstyle{plain}
\newtheorem{theorem}{Theorem}[section]

\newtheorem{lemma}[theorem]{Lemma}
\newtheorem{corollary}[theorem]{Corollary}
\newtheorem{conjecture}[theorem]{Conjecture}

\theoremstyle{definition}
\newtheorem{definition}[theorem]{Definition}

\theoremstyle{remark}

\DeclareMathOperator{\diam}{diam}

\DeclareMathOperator{\vol}{Vol}
\DeclareMathOperator{\sys}{Sys}

\newcommand{\norm}[1]{\lVert#1\rVert}

\title[Sharp systolic inequality for tori and beyond]
{Sharp systolic inequality for tori and beyond}

\author{Qiang Huo}
\address{School of Mathematical Sciences,
Beijing University of Posts and Telecommunications,
Beijing 100876, China, and
Key Laboratory of Mathematics and Information Networks
(Beijing University of Posts and Telecommunications),
Ministry of Education, Beijing 100876, China}
\email{qianghuo@ustc.edu.cn}

\author{Kangbo Ouyang}
\address{School of Mathematical Sciences,
University of Science and Technology of China,
Hefei 230026, China}
\email{oy19981231@mail.ustc.edu.cn}

\author{Ruxi Shi}
\address{Shanghai Center for Mathematical Sciences,
Fudan University, Shanghai 200438, China}
\email{ruxishi@fudan.edu.cn}

\author{Masaki Tsukamoto}
\address{Department of Mathematics,
Kyoto University, Kyoto 606-8502, Japan}
\email{tsukamoto.masaki.2e@kyoto-u.ac.jp}



\thanks{Q.H. was partially supported by National Key Research
and Development Program of China 2024YFA1013600,
China Postdoctoral Science Foundation 2025M773065, and
Fundamental Research Funds
for the Central Universities WK0010250102.
K.O. was partially supported
by the National Natural Science Foundation of China
(Grant Nos.~12371196 and 12426201).
R.S. was supported by the NSFC Nos.~12571198
and 12231013.
M.T. was supported by JSPS KAKENHI JP25K06974.}

\date{}

\usepackage[hidelinks]{hyperref}

\begin{document}

\begin{abstract}
We develop an approach to systolic geometry
based on functional inequalities.
Using this approach, we prove Gromov's volume
comparison conjecture for tori in all dimensions
and establish the sharp systolic inequality
\[
 \sys(\mathbb{T}^n,g)
 \leq \frac{\sqrt{n}}{3^{1/4}}
 \vol(\mathbb{T}^n,g)^{1/n}
\]
for every Riemannian metric $g$ on $\mathbb{T}^n$
and every $n\geq 2$.
Both the growth rate $\sqrt{n}$ and
the universal constant $3^{-1/4}$ are optimal.

Our proof relies on two functional inequalities.
The first is an integral inequality for local
Sobolev constants.
The second is a weighted Sobolev inequality
on the universal cover of a closed connected
iso-enlargeable Riemannian manifold.
Together, these inequalities yield an averaged
volume comparison theorem for iso-enlargeable
manifolds.
\end{abstract}

\maketitle

\section{Introduction}
\label{section: introduction}

\subsection{Sharp systolic inequality for tori}
\label{subsection: sharp systolic inequality for tori}

Let $(M,g)$ be a Riemannian manifold.
We denote by $d_g$ 
the distance function on $M$ defined
by the Riemannian metric $g$. 
We define the \textbf{systole} $\sys(M,g)$
to be the infimum of the lengths of noncontractible
closed curves in $M$.
We write $\vol(M,g)$ or $\vol_g M$
for the Riemannian volume of $(M,g)$.
Every Riemannian metric $g$ in this paper is 
assumed to be 
$C^\infty$.

Let $\mathbb{T}^n = \mathbb{R}^n/\mathbb{Z}^n$
be the $n$-dimensional torus.
It is a long-standing problem in systolic geometry
to understand the relation between the systole and
the volume of $\mathbb{T}^n$ equipped with an
\emph{arbitrary} Riemannian metric.
One of the main purposes of this paper is to establish
the following sharp systolic inequality for tori.

\begin{theorem}
 \label{theorem: sharp systolic inequality for tori}
 Let $n\geq 2$ be an integer, and let $g$ be an arbitrary
 Riemannian metric on $\mathbb{T}^n$. Then we have
 \begin{equation}
   \label{eq: sharp systolic inequality for tori}
   \sys(\mathbb{T}^n,g) \leq \frac{\sqrt{n}}{3^{1/4}}
   \vol(\mathbb{T}^n,g)^{1/n}.
 \end{equation}
Equality holds if and only if $n=2$ and, up to scaling,
$(\mathbb{T}^2,g)$ is isometric to the flat hexagonal torus
\[
 \mathbb{C}/(\mathbb{Z}+\mathbb{Z}e^{\pi i/3})
\]
equipped with the metric induced by the standard
Euclidean metric on $\mathbb{C}$.
\end{theorem}

We will in fact prove a stronger result,
but we begin with this statement for
the sake of simplicity.
Our main results will be given in
\S\ref{subsection: main result}.
The purpose of this subsection is to explain
the background of Theorem
\ref{theorem: sharp systolic inequality for tori}.

The history of systolic geometry goes back to
a remarkable theorem of Loewner in 1949
(see \cite[p.~71]{Pu52}).
He proved that every Riemannian metric $g$
on the two-dimensional torus $\mathbb{T}^2$ satisfies
\begin{equation}
 \label{eq: Loewner inequality}
 \sys(\mathbb{T}^2,g) \leq
 \frac{\sqrt{2}}{3^{1/4}}
 \vol(\mathbb{T}^2,g)^{1/2},
\end{equation}
with equality attained precisely by the flat
hexagonal torus, up to scaling.
This is known as \emph{Loewner's torus inequality}.
Thus, the case $n=2$ of Theorem
\ref{theorem: sharp systolic inequality for tori}
is precisely Loewner's torus inequality.
The proof of Loewner's inequality is based on
the uniformization theorem, which tells us that
every Riemannian metric on $\mathbb{T}^2$ is
conformal to a flat metric.
See e.g. \cite[\S 1.B]{Gro96}.
This argument does not extend to dimensions
$n\geq 3$.

The extension of Loewner's inequality to higher
dimensions turned out to be a very difficult problem.
It was finally achieved by Gromov
in his celebrated paper \cite{Gro83} in 1983.
He proved that for every $n\geq 2$
there exists a constant $C_n>0$ such that
every Riemannian metric $g$ on $\mathbb{T}^n$ satisfies
\begin{equation}
 \label{eq: Gromov systolic inequality}
 \sys(\mathbb{T}^n,g)
 \leq C_n \vol(\mathbb{T}^n,g)^{1/n}.
\end{equation}
In fact, Gromov established this inequality
for a much wider class of manifolds,
called essential manifolds.
The key idea of Gromov's proof is to develop
an analogue of minimal surface theory in
infinite-dimensional Banach spaces.
The exposition of Guth \cite{GuthSystolic} 
beautifully explains the idea.

Although Gromov's work was a major breakthrough,
the estimate of the constant $C_n$
was far from optimal.
The explicit upper bound given by Gromov is
\[
 C_n < 6(n+1)n^n\sqrt{(n+1)!},
\]
which grows extremely rapidly with the dimension $n$.
Wenger \cite{Wen08} simplified
Gromov's proof and improved the estimate of $C_n$ to
\[
 C_n \leq 6\cdot 27^n(n+1)!.
\]

A major improvement was obtained by Guth
\cite{Gut10} in 2010.
Inspired by the minimal hypersurface approach
of Schoen and Yau
to positive scalar curvature \cite{SY79},
Guth developed a completely different approach
to the systolic inequality for tori.
His proof is based on an induction on the dimension
using almost volume-minimizing hypersurfaces.
With this approach, he obtained the estimate
\[
 C_n \leq 8n.
\]
This was a substantial improvement:
the upper bound for $C_n$ became linear in $n$.
Nakamura \cite[Theorem~2.3]{Nak13} improved this to 
\[ C_n \leq (n!)^{1/n} < n. \]
See also Nabutovsky
\cite[Theorem 1.3]{Nabutovsky}.

However, the linear bound in $n$ does not yet achieve
the conjectured optimal growth rate of $\sqrt{n}$
(see \cite[p.~1689]{Gut10}).
Indeed, a random lattice construction based on
the classical Minkowski--Hlawka theorem shows that
for every $n\geq 2$ there exists a flat metric $g$
on $\mathbb{T}^n$ satisfying
\[
 \sys(\mathbb{T}^n,g) \geq
 c\sqrt{n}\,\vol(\mathbb{T}^n,g)^{1/n},
\]
where $c>0$ is a universal constant
(see \cite[\S 2.D.5, p.~312]{Gro96}).
Thus, $\sqrt{n}$ is the best possible growth rate
of $C_n$.
Now Theorem 
\ref{theorem: sharp systolic inequality for tori}
achieves not only this optimal growth rate
but also the best possible universal constant
in front of $\sqrt{n}$.

We would like to emphasize that Theorem 
\ref{theorem: sharp systolic inequality for tori}
is not the end of the story.
There still remain very interesting problems.
Set 
\[ D_n = \sup\left\{ 
    \frac{\sys(\mathbb{T}^n, g)}
    {\sqrt{n} \vol(\mathbb{T}^n, g)^{1/n}}\, \middle|\, 
    \text{$g$ is a Riemannian metric on $\mathbb{T}^n$}
  \right\}. \]
Theorem \ref{theorem: sharp systolic inequality for tori}
shows that 
\[ \sup_{n\geq 2} D_n = D_2 = 3^{-1/4}
    = 0.759835\ldots. \]
However, we do not know the exact value of each individual 
$D_n$ for any $n\geq 3$.

We denote by $D_n^{\mathrm{flat}}$ the constant obtained
by restricting the supremum in the definition of $D_n$
to flat Riemannian metrics on $\mathbb{T}^n$.
Clearly,
\[
 D_n^{\mathrm{flat}} \leq D_n.
\]
By Loewner's torus inequality, equality holds for $n=2$.
It is natural to ask whether this equality holds
in higher dimensions as well.

The problem of determining $D_n^{\mathrm{flat}}$
is equivalent to finding the maximal density of
lattice sphere packings in $\mathbb{R}^n$.
Indeed, every flat torus is isometric to
$\mathbb{R}^n/\Lambda$ for some lattice $\Lambda$,
and its systole is twice the packing radius of $\Lambda$.

In dimensions $3$, $8$ and $24$, the densest lattice
sphere packings are given by the face-centered cubic
lattice in $\mathbb{R}^3$, the $E_8$ lattice in
$\mathbb{R}^8$ and the Leech lattice in $\mathbb{R}^{24}$,
respectively (see \cite[p.~1004]{CK09}).
It follows that
\begin{align*}
 D_3 &\geq D_3^{\mathrm{flat}}
     = \frac{2^{1/6}}{\sqrt{3}}
     = 0.648053\ldots,\\
 D_8 &\geq D_8^{\mathrm{flat}}
     = \frac{1}{2},\\
 D_{24} &\geq D_{24}^{\mathrm{flat}}
     = \frac{1}{\sqrt{6}}
     = 0.408248\ldots.
\end{align*}
We do not know whether equality holds
in any of these three inequalities.

\subsection{Main result}
\label{subsection: main result}

Our starting point is a conjecture of Gromov
\cite[\S 1.A]{Gro86}, which we state in the form
given by Guth \cite[p.~1688]{Gut10}.
Throughout this paper, $B(x,R)$ denotes the open ball
of radius $R$ centered at $x$.
We write $B_g(x,R)$ when we wish to specify the metric $g$.
Let $\omega_n$ denote the volume of the Euclidean unit ball
in $\mathbb{R}^n$.

\begin{conjecture}[Gromov]
 \label{conjecture: Gromov}
 Let $g$ be a Riemannian metric on $\mathbb{T}^n$.
 For every $0<R<\sys(\mathbb{T}^n,g)/2$,
 there exists a point $x\in\mathbb{T}^n$ such that
 \[
  \vol_g B_g(x,R) \geq \omega_n R^n.
 \]
\end{conjecture}

Conjecture~\ref{conjecture: Gromov} is equivalent
to \emph{generalized Geroch conjecture}
(see \cite[\S 7]{GuthSystolic}).
The latter asserts that, for every Riemannian metric
$g$ on $\mathbb{T}^n$ and every $R>0$,
\[
 \max_{\tilde{x}\in\mathbb{R}^n}
 \vol_{\tilde{g}} B_{\tilde{g}}(\tilde{x},R)
 \geq \omega_n R^n,
\]
where $\tilde{g}$ is the lift of $g$ to the universal
cover $\mathbb{R}^n$.
Indeed, this implies Conjecture~\ref{conjecture: Gromov}
since the covering projection is injective
on every ball of radius less than half the systole.
Conversely, it suffices to apply
Conjecture~\ref{conjecture: Gromov}
to the finite covers $\mathbb{R}^n/k\mathbb{Z}^n$
equipped with the lifted metrics,
whose systoles tend to infinity as $k\to\infty$.

Guth \cite[Corollary~3]{Gut11} proved a weaker
version of the generalized Geroch conjecture
in which $\omega_n$ is replaced by a positive
constant $\delta(n)$ depending only on $n$.
In fact, his result applies to the universal
cover of every closed aspherical Riemannian
$n$-manifold.

Braun and Sauer \cite[Theorem~1.3]{BS21}
established a similar estimate for all closed
rationally essential Riemannian manifolds.

Recently, Chodosh and Vikman \cite[Theorem~3]{CV26}
proved the generalized Geroch conjecture
in dimension two.
Moreover, they showed that equality in the above
inequality holds for some $R>0$ if and only if
$g$ is flat.
They also established a hyperbolic analogue
for closed orientable surfaces of genus at least two
\cite[Theorem~4]{CV26}.

In this paper, we prove
Conjecture~\ref{conjecture: Gromov}
and hence the generalized Geroch conjecture
in all dimensions.\footnote{
We believe that our approach can also be used
to analyze the equality case in higher dimensions.
However, to avoid making the present paper
too long, we leave this question for a future paper.
}

In fact, we establish an averaged version
of the conjecture for a wider class of manifolds,
called \emph{iso-enlargeable manifolds}.
Let us recall Gromov's definition \cite[\S 4]{Gro18}.

\begin{definition}
 \label{definition: iso-enlargeability}
 A closed connected Riemannian manifold $(M,g)$
 of dimension $n$ is said to be \textbf{iso-enlargeable}
 if, for every $\varepsilon>0$, there exist
 \begin{itemize}
  \item a connected oriented Riemannian $n$-manifold $N$
  (without boundary),
  \item a local isometry $\rho \colon N\to M$,
  \item a smooth $\varepsilon$-Lipschitz map
  $\Phi \colon N\to S^n$
  of nonzero degree which is constant outside a compact
  subset of $N$.\footnote{
Since $\Phi$ is constant outside a compact subset of $N$,
its degree is well-defined even when $N$ is noncompact.
In this case, it can be computed by counting, with signs,
the preimages of a regular value different from
the constant value at infinity.
By a standard smooth approximation argument,
the smoothness assumption on $\Phi$ can be dropped
without changing the definition.
  }
 \end{itemize}
 Here $S^n = \{x\in \mathbb{R}^{n+1}\mid |x| = 1\}$
is equipped with the standard round metric.
\end{definition}

We do not require $N$ to be compact or complete.
If we require $\rho$ to be a covering map, we recover
the usual notion of \emph{enlargeability}.
Since any two Riemannian metrics on a closed manifold
are bi-Lipschitz equivalent, iso-enlargeability
is independent of the choice of metric.
Indeed, if we replace the metric $g$ on $M$
by another metric $g'$, then we simply replace
the metric $\rho^*g$ on $N$ by $\rho^*g'$.
The bi-Lipschitz constant between these two metrics
on $N$ is bounded independently of $N$ and $\rho$.

We note that every closed connected iso-enlargeable
manifold of positive dimension has infinite
fundamental group.\footnote{
This fact is presumably well known to specialists,
although we have not found it explicitly stated
in the literature.
It follows, for instance, from the path-lifting
argument in
\S\ref{subsection: proof of Sobolev 
inequality on the universal cover} of the present paper.
Indeed, if $M$ has finite fundamental group, then the universal
cover $\widetilde{M}$ would be compact.
Applying the argument there with $K=\widetilde{M}$,
we obtain, for sufficiently small $\varepsilon>0$,
a local isometry $\widetilde{M}\to N$,
which is surjective by compactness and connectedness.
Since $\Phi$ is also surjective, we have
$\diam S^n\leq\varepsilon\diam\widetilde{M}$,
a contradiction.
}

Every torus $\mathbb{T}^n$ is iso-enlargeable.
Indeed, we may equip $\mathbb{T}^n$ with the standard
flat metric and consider its universal covering
$\rho \colon \mathbb{R}^n \to \mathbb{T}^n$.
Take a smooth map $\Phi\colon \mathbb{R}^n\to S^n$
of degree one which is constant outside a compact set.
Then the maps $\Phi_R(x)=\Phi(x/R)$ have degree one
and their Lipschitz constants tend to zero
as $R\to\infty$.
More generally, every closed connected manifold admitting
a Riemannian metric of nonpositive sectional curvature
is iso-enlargeable (see \cite[\S 4]{Gro18}).
An iso-enlargeable manifold need not be aspherical.
For example, for $n\geq 3$, the connected sum
$\mathbb{T}^n\#\mathbb{T}^n$ is iso-enlargeable
since it admits a map
of degree one onto $\mathbb{T}^n$,
whereas it is not aspherical.

Now we are ready to present our main result.

\begin{theorem}[Main Theorem]
 \label{theorem: volume comparison}
 Let $(M,g)$ be a closed connected iso-enlargeable
 Riemannian manifold of dimension $n\geq 1$.
 Then there exists a probability measure $\mu$ on $M$,
 absolutely continuous with respect to Riemannian volume,
 such that for every $0\leq R\leq\sys(M,g)/2$ we have
 \begin{equation}
  \label{eq: ball comparison}
  \int_M \vol_g B_g(x,R)\,d\mu(x) \geq \omega_n R^n.
 \end{equation}
 Moreover, $\mu$ can be chosen to depend only on
 the conformal class of $g$.
\end{theorem}

The conformal invariance of $\mu$ is not needed
to deduce the sharp systolic inequality.
However, it seems to be a distinctive feature
of our approach, and we plan to explore further applications
in a future paper.

In Conjecture~\ref{conjecture: Gromov}, the center $x$
may depend on the radius $R$.
Theorem \ref{theorem: volume comparison} 
shows that the Euclidean lower bound holds on average
over the centers with respect to the \emph{single probability
measure} $\mu$ for all radii up to half the systole.

The idea of averaging the volumes of balls
over their centers also plays a central role
in the work of Chodosh and Vikman 
\cite{CV26}.\footnote{
See also Katz and Sabourau
\cite[Proposition~3.3]{KS24}
for a related averaging argument.
}
Indeed, their proof of Theorem~3 in \cite{CV26}
establishes an averaged volume comparison
on the universal cover of $\mathbb{T}^2$
with respect to a suitable probability measure
independent of the radius.
Their construction of such a measure
relies on the uniformization theorem.
In our approach, we construct the measure
within a general framework of functional inequalities
which applies in arbitrary dimensions.

Conjecture \ref{conjecture: Gromov} is included in 
the following corollary.

\begin{corollary}
  \label{corollary: Gromov}
  Let $(M,g)$ be a closed connected iso-enlargeable
 Riemannian manifold of dimension $n\geq 1$.
 For every $0\leq R\leq \sys(M,g)/2$, there exists 
 $x\in M$ such that 
 \[ \vol_g B_g(x, R) \geq \omega_n R^n. \] 
\end{corollary}

\begin{proof}
Let $0\leq R \leq \sys(M,g)/2$.
Since $\mu$ is a probability measure,
\eqref{eq: ball comparison} immediately implies
that there exists a point $x\in M$ such that
\[
 \vol_g B_g(x,R)\geq \omega_n R^n.
\]
\end{proof}

We have the following systolic inequality
for iso-enlargeable manifolds.

\begin{corollary}
 \label{corollary: systolic inequality}
 Let $(M,g)$ be a closed connected iso-enlargeable
 Riemannian manifold of dimension $n\geq 1$.
 Then
 \begin{equation}
  \label{eq: systolic inequality from volume comparison}
  \sys(M,g)
  \leq 2\omega_n^{-1/n}\vol(M,g)^{1/n}.
 \end{equation}
\end{corollary}

\begin{proof}
Since the volume of any ball is at most $\vol(M,g)$,
taking $R=\sys(M,g)/2$ in Corollary 
\ref{corollary: Gromov}, we obtain
\[
 \vol(M,g) \geq \omega_n
 \left(\frac{\sys(M,g)}{2}\right)^n.
\]
\end{proof}

Now we can prove Theorem 
\ref{theorem: sharp systolic inequality for tori}.

\begin{proof}[Proof of 
  Theorem~\ref{theorem: sharp systolic inequality for tori}]
 Recall that $\omega_n$ is the volume of the Euclidean
unit ball in $\mathbb{R}^n$, given by
\[
 \omega_n=\frac{\pi^{n/2}}{\Gamma(n/2+1)}.
\]
In particular, we have 
\[ \omega_1 = 2, \qquad 
 \omega_2 = \pi, \qquad
 \omega_3=\frac{4\pi}{3},\qquad
 \omega_4=\frac{\pi^2}{2},\qquad
 \omega_{n+2}=\frac{2\pi}{n+2}\omega_n.
\]

 We claim that
 \[
  2\omega_n^{-1/n}<\frac{\sqrt{n}}{3^{1/4}}
  \qquad (n\geq 3).
 \]
 Indeed, set 
 \[ a_n=\omega_n
    \left(\frac{\sqrt{n}}{2\cdot 3^{1/4}}\right)^n. \]
 Then 
 \[ a_3= \frac{\pi}{2\cdot 3^{1/4}} 
       = 1.1935471039\ldots >1, 
   \qquad  
    a_4=  \frac{\pi^2}{6}>1 \] 
 and
 \[
  \frac{a_{n+2}}{a_n}
  =\frac{\pi}{2\sqrt{3}}\left(1+\frac{2}{n}\right)^{n/2}
  \geq \frac{\pi}{\sqrt{3}}>1
  \qquad (n\geq 2).
 \]
 Here we have used 
 Bernoulli's inequality
 $(1+x)^y \geq 1 + xy$ for $x\geq 0$ and $y\geq 1$
 in the first inequality.

 Hence $a_n>1$ for all $n\geq 3$, as claimed.
 Applying Corollary~\ref{corollary: systolic inequality}
 to $\mathbb{T}^n$, we obtain strict inequality in
 \eqref{eq: sharp systolic inequality for tori}
 for every $n\geq 3$.
 The case of $n=2$, including the equality case,
 is precisely Loewner's torus inequality
 \eqref{eq: Loewner inequality}.
\end{proof}

We conclude this subsection with a remark on
scalar curvature.
As Guth explains in 
\cite[\S 7]{GuthSystolic},
the volume comparison conjecture for tori implies
the Geroch conjecture
that $\mathbb{T}^n$ admits
no Riemannian metric of positive scalar curvature.
(The Geroch conjecture itself was first proved 
by Schoen and Yau
\cite{SY79} for $n\leq 7$
and by Gromov and Lawson
\cite{GL80} in all dimensions.)
Indeed, this follows by considering the asymptotic
expansion of the volumes of small geodesic balls
as $R\to 0$ (see e.g. \cite[\S 7]{GuthSystolic}).

The same argument applied to
Theorem~\ref{theorem: volume comparison}
shows that no closed connected iso-enlargeable manifold
admits a Riemannian metric of positive scalar curvature.
This result itself is included in Gromov's Spherical
Lipschitz Bound Theorem 
\cite[\S 3]{Gro18}
(see also the discussion of regularity in
\cite[\S 1]{Gro18}).
The key point is that 
our proof is based on the functional inequalities
presented in the next section.
It uses neither minimal hypersurfaces nor
the Dirac operator.

\section{Functional inequalities and the proof of 
Theorem \ref{theorem: volume comparison}}
\label{section: functional inequalities and the 
proof of main theorem}

It is a classical fact that the Euclidean
isoperimetric inequality is equivalent to
the sharp $L^1$ Sobolev inequality
(see e.g. \cite[\S 4.6]{Bae19}).
Let us briefly recall this equivalence.

The isoperimetric inequality in $\mathbb{R}^n$
($n\geq 2$) states that
\begin{equation}
 \label{eq: Euclidean isoperimetric inequality}
 n\omega_n^{1/n}\vol(\Omega)^{(n-1)/n}
 \leq \vol_{n-1}(\partial\Omega)
\end{equation}
for every bounded open set $\Omega\subset\mathbb{R}^n$
with smooth boundary.
Here $\omega_n$ denotes the volume of the Euclidean
unit ball in $\mathbb{R}^n$.

This is equivalent to the following sharp
Sobolev inequality:
\begin{equation}
 \label{eq: Euclidean Sobolev inequality}
 n\omega_n^{1/n}
 \left(
   \int_{\mathbb{R}^n}|f(x)|^{\frac{n}{n-1}}\,dx
 \right)^{\frac{n-1}{n}}
 \leq
 \int_{\mathbb{R}^n}|\nabla f(x)|\,dx
\end{equation}
for every $f\in C_c^\infty(\mathbb{R}^n)$.

One can deduce
\eqref{eq: Euclidean isoperimetric inequality}
from \eqref{eq: Euclidean Sobolev inequality}
by approximating the characteristic function
of $\Omega$ by smooth functions.
Conversely, one can deduce
\eqref{eq: Euclidean Sobolev inequality}
from \eqref{eq: Euclidean isoperimetric inequality}
by applying the latter to the superlevel sets of $|f|$
and using the coarea formula.

The purpose of this section is to 
present an analogous framework of
functional inequalities for systolic geometry 
and prove Theorem
\ref{theorem: volume comparison}
(Main Theorem).

\subsection{Functional inequalities}
\label{subsection: functional inequalities}

In \eqref{eq: Euclidean Sobolev inequality},
both integrals are taken with respect to Lebesgue measure.
For our purposes it is important to allow
\emph{different measures} 
on the two sides of the inequality.
Our first result gives an upper bound for the average
of the Sobolev constants on balls of a fixed radius.

\begin{theorem}[An integral inequality for 
  local Sobolev constants]
 \label{theorem: local Sobolev constants}
 Let $(M,g)$ be a closed connected Riemannian manifold.
 Let $\mu$ be a Borel probability measure on $M$
 and let $\nu$ be a finite Borel measure on $M$.
 Let $1<p,q<\infty$ satisfy $1/p+1/q=1$, and let $R>0$.
 Suppose that a Borel function $b\colon M\to[0,\infty)$
 satisfies
 \begin{equation}
  \label{eq: local Sobolev inequality}
  b(x)\left(\int_M |f|^p\,d\mu\right)^{1/p}
  \leq \int_M |\nabla f|\,d\nu
 \end{equation}
 for every $x\in\operatorname{supp}\mu$ and every
 $f\in C_c^1(B_g(x,R))$.
 Then we have
 \begin{equation}
  \label{eq: average of local Sobolev constants}
  R\int_M b(x)\,d\mu(x)
  \leq q\int_M \mu(B_g(y,R))^{1/q}\,d\nu(y).
 \end{equation}
\end{theorem}

Here $C^1_c(B_g(x, R))$ is the space of
$C^1$ functions on $M$ with support
contained in the open ball $B_g(x,R)$.
We note that \eqref{eq: local Sobolev inequality}
represents a
Sobolev inequality on the ball $B_g(x, R)$
with the Sobolev constant $b(x)$, and 
\eqref{eq: average of local Sobolev constants}
provides an upper bound on its average.

Note that
the exponent $q$ in 
Theorem \ref{theorem: local Sobolev constants}
can be chosen independently
of the dimension of $M$.
Let $n=\dim M$, and assume $n\geq 2$.
In our application below, we take $q=n$,
so that $p=n/(n-1)$ as in
\eqref{eq: Euclidean Sobolev inequality}.

Let $dv_g$ denote the Riemannian volume measure on 
$(M,g)$.
Given a probability measure $\mu$ on $M$
absolutely continuous with respect to $dv_g$,
we set
\begin{equation}
 \label{eq: definition of nu}
 \theta_g=\left(\frac{d\mu}{dv_g}\right)^{(n-1)/n},
 \qquad d\nu_g=\theta_g\,dv_g.
\end{equation}
This choice of $\nu_g$ relates the right-hand side
of \eqref{eq: average of local Sobolev constants}
to the average volume of balls in \eqref{eq: ball comparison}.
Indeed, for $p=n/(n-1)$, we have 
\[
 \int_M \theta_g^p\,dv_g
 = \int_M \frac{d\mu}{dv_g}\,dv_g
 = \mu(M)=1.
\]
Hence, by H\"older's inequality,
\[
 \begin{aligned}
  \int_M \mu(B_g(y,R))^{1/n}\,d\nu_g(y)
  &= \int_M \mu(B_g(y,R))^{1/n}\theta_g(y)\,dv_g(y)\\
  &\leq
  \left(\int_M \mu(B_g(y,R))\,dv_g(y)\right)^{1/n}.
 \end{aligned}
\]
On the other hand, by Fubini's theorem,
\[
 \begin{aligned}
  \int_M \mu(B_g(y,R))\,dv_g(y)
  &= \int_M\int_M
  \mathbf{1}_{\{d_g(x,y)<R\}}\,d\mu(x)\,dv_g(y)\\
  &= \int_M\int_M
  \mathbf{1}_{\{d_g(x,y)<R\}}\,dv_g(y)\,d\mu(x)\\
  &= \int_M \vol_g B_g(x,R)\,d\mu(x).
 \end{aligned}
\]
Combining these two estimates, we obtain
\begin{equation}
 \label{eq: average volume estimate}
 \int_M \mu(B_g(y,R))^{1/n}\,d\nu_g(y)
 \leq
 \left(\int_M \vol_g B_g(x,R)\,d\mu(x)\right)^{1/n}.
\end{equation}

We would therefore like to find a \emph{single}
probability measure $\mu$ for which
\eqref{eq: local Sobolev inequality} holds with
$\nu=\nu_g$ and the constant function
$b(x)=n\omega_n^{1/n}$ for all $0<R\leq\sys(M,g)/2$.
For iso-enlargeable manifolds, our second result below
provides such a measure by means of a Sobolev inequality
on the universal cover.

Let $\pi\colon\widetilde{M}\to M$ be the universal covering
and set $\tilde{g}=\pi^*g$.
For a Borel measure $\lambda$ on $M$,
we denote its lift to $\widetilde{M}$ by $\tilde{\lambda}$.
Thus $\tilde{\lambda}(A)=\lambda(\pi(A))$
for every Borel set $A\subset\widetilde{M}$
on which $\pi$ is injective.
We write $C_c^1(\widetilde{M})$ for the space of
compactly supported $C^1$ functions on $\widetilde{M}$.

\begin{theorem}[A Sobolev inequality on the universal cover]
 \label{theorem: Sobolev inequality on the universal cover}
 Let $(M,g)$ be a closed connected iso-enlargeable
 Riemannian manifold of dimension $n\geq 2$.
 Then there exists a probability measure $\mu$ on $M$,
 absolutely continuous with respect to Riemannian volume,
 such that
 \begin{equation}
  \label{eq: Sobolev inequality on the universal cover}
  n\omega_n^{1/n}
  \left(\int_{\widetilde{M}} |f|^{\frac{n}{n-1}}\,
  d\tilde{\mu}\right)^{\frac{n-1}{n}}
  \leq
  \int_{\widetilde{M}} |\nabla_{\tilde{g}}f|\,
  d\tilde{\nu}_g
 \end{equation}
 for every $f\in C_c^1(\widetilde{M})$,
 where $\nu_g$ is defined by \eqref{eq: definition of nu}
 and $\tilde{\nu}_g$ is its lift to 
 $\tilde{M}$.
 Moreover, $\mu$ can be chosen to depend only on
 the conformal class of $g$.
\end{theorem}

Note the striking similarity between
\eqref{eq: Sobolev inequality on the universal cover}
and the Euclidean Sobolev inequality
\eqref{eq: Euclidean Sobolev inequality}.
Both the exponent and the constant are exactly the same.
Indeed, for a flat torus, taking $\mu$ to be
the normalized Riemannian volume measure,
we recover precisely the Euclidean Sobolev inequality.

The choice of the two measures
$\mu$ and $\nu_g$ is natural from the viewpoint
of conformal geometry.
Indeed, let $g'=e^{2u}g$, where $u$ is a smooth
function on $M$.
Keeping $\mu$ fixed, we have
\[
 dv_{g'}=e^{nu}dv_g,\qquad
 \theta_{g'}=e^{-(n-1)u}\theta_g.
\]
Hence
\[
 d\nu_{g'}=\theta_{g'}\,dv_{g'}
 =e^u\,d\nu_g.
\]
On the other hand, setting $\tilde{u}=u\circ\pi$,
we have
\[
 |\nabla_{\tilde{g}'}f|_{\tilde{g}'}
 =e^{-\tilde{u}}|\nabla_{\tilde{g}}f|_{\tilde{g}},
 \qquad
 d\tilde{\nu}_{g'}=e^{\tilde{u}}d\tilde{\nu}_g.
\]
Therefore both sides of
\eqref{eq: Sobolev inequality on the universal cover}
are conformally invariant.

We will prove Theorems~\ref{theorem: local Sobolev constants}
and~\ref{theorem: Sobolev inequality on the universal cover}
in later sections.
In the next subsection we deduce
Theorem~\ref{theorem: volume comparison}
from these two results.

 \subsection{Proof of Theorem 
 \ref{theorem: volume comparison}}
\label{subsection: proof of main theorem}

Here we prove 
Theorem \ref{theorem: volume comparison},
assuming Theorems 
\ref{theorem: local Sobolev constants} and 
\ref{theorem: Sobolev inequality on the universal cover}.
Let $(M,g)$ be a closed connected iso-enlargeable
Riemannian manifold of dimension $n\geq 1$.
Recall that our goal is to find a probability measure
$\mu$ on $M$, absolutely continuous with respect to
Riemannian volume, such that
\begin{equation} \label{eq: ball comparison revisited}
 \int_M \vol_g B_g(x,R)\, d\mu(x) \geq \omega_n R^n 
\end{equation} 
holds for every
$0\leq R\leq\sys(M,g)/2$.
Moreover, we want $\mu$ to depend only on
the conformal class of $g$.

If $n=1$, then $(M,g)$ is a circle of length $\sys(M,g)$.
Hence $\vol_g B_g(x,R)=2R=\omega_1 R$
for every $x\in M$ and every $0\leq R\leq\sys(M,g)/2$.
We may therefore choose any smooth probability measure
on $M$ independently of $g$.

Suppose now that $n\geq 2$.
Let $\mu$ be the probability measure given by
Theorem~\ref{theorem: Sobolev inequality on 
the universal cover},
chosen to depend only on the conformal class of $g$.
Since \eqref{eq: ball comparison revisited} 
is trivial for $R=0$,
we fix $0<R\leq\sys(M,g)/2$.

Let $x\in M$ and choose a lift $\tilde{x}\in\widetilde{M}$.
We claim that $\pi$ restricts to a diffeomorphism
\[
 B_{\tilde{g}}(\tilde{x},R)\longrightarrow B_g(x,R).
\]
Surjectivity follows by lifting minimizing geodesics
starting at $x$.
If two distinct points of $B_{\tilde{g}}(\tilde{x},R)$
had the same image under $\pi$, we could join them
by a path through $\tilde{x}$ of length strictly less
than $2R$.
Its projection would be a noncontractible closed curve
of length less than $2R\leq\sys(M,g)$, a contradiction.

Given $f\in C_c^1(B_g(x,R))$, restrict $f\circ\pi$
to $B_{\tilde{g}}(\tilde{x},R)$ and extend it by zero
to obtain $\tilde{f}\in C_c^1(\widetilde{M})$.
Since $\pi$ is a local isometry, we see from the definition
of the lifted measures that
\eqref{eq: Sobolev inequality on the universal cover}
for $\tilde{f}$ is precisely
\eqref{eq: local Sobolev inequality} for $f$ with
\[
 p=\frac{n}{n-1},\qquad q=n,\qquad
 \nu=\nu_g,\qquad b(x)=n\omega_n^{1/n}.
\]

We now apply Theorem~\ref{theorem: local Sobolev constants}.
Since $\mu(M)=1$, combining
\eqref{eq: average of local Sobolev constants}
with \eqref{eq: average volume estimate} gives
\[
 n\omega_n^{1/n}R
 \leq n\int_M \mu(B_g(y,R))^{1/n}\,d\nu_g(y)
 \leq n\left(\int_M \vol_g B_g(x,R)\,d\mu(x)\right)^{1/n}.
\]
Dividing by $n$ and raising both sides to the $n$th power,
we obtain \eqref{eq: ball comparison revisited}.
\qed

\section{Proof of Theorem
\ref{theorem: local Sobolev constants}}
\label{section: proof of theorem: local Sobolev constants}

Here we prove
Theorem~\ref{theorem: local Sobolev constants}.
Let $(M,g)$ be a closed connected Riemannian manifold,
and let $\mu$ be a Borel probability measure on $M$.
Let $\nu$ be a finite Borel measure on $M$,
and let $p,q>1$ satisfy $1/p+1/q=1$.
Let $R>0$ and let $b\colon M\to[0,\infty)$
be a Borel function.
We assume the local Sobolev inequality
\begin{equation}
 \label{eq: local Sobolev inequality revisited}
 b(x)\left(\int_M |f|^p\,d\mu\right)^{1/p}
 \leq \int_M |\nabla f|\,d\nu
\end{equation}
for every $x\in\operatorname{supp}\mu$ and every
$f\in C_c^1(B_g(x,R))$.
We would like to prove
\[
 R\int_M b(x)\,d\mu(x)
 \leq q\int_M \mu(B_g(y,R))^{1/q}\,d\nu(y).
\]

\subsection{Motivation}
\label{subsection: motivation}
In this subsection,
we explain the geometric idea behind the proof,
leaving aside some technical details.
Logically, the readers may skip this subsection.

Imagine that we place an open ball of radius $R/2$
at every point of $M$.
We let these balls shrink at different rates,
keeping their centers fixed.
We denote by
\[
 \mathcal{B}_x(t)=B_g(x,r_x(t))
\]
the open ball centered at $x$ at time $t\geq 0$.
In particular, $r_x(0)=R/2$ for all $x\in M$.

For each $x\in M$, consider the set of centers
of all the balls intersecting $\mathcal{B}_x(t)$:
\[
 A_x(t)=\{y\in M\mid
 \mathcal{B}_x(t)\cap\mathcal{B}_y(t)\neq\varnothing\}.
\]
Since two open balls of positive radii intersect
if and only if the distance between their centers
is less than the sum of their radii, we have
\[
 A_x(t)=\{y\in M\mid d_g(x,y)<r_x(t)+r_y(t)\}
\]
as long as all the radii are positive.
In particular,
\[
 A_x(0)=B_g(x,R).
\]
As the balls shrink, the sets $A_x(t)$
form a decreasing family of subsets of $B_g(x,R)$.

Our idea is to use the indicator functions
of the sets $A_x(t)$ as test functions $f$ in
\eqref{eq: local Sobolev inequality revisited}.
Of course, in the actual proof we will have to
replace them by suitable smooth approximations.

An important feature of this construction is that,
although the sets $A_x(t)$ are generally no longer
balls, they retain the symmetry
\[
 y\in A_x(t)\quad\Longleftrightarrow\quad x\in A_y(t).
\]
In other words, if we set
\[
 P_{xy}(t)=\mathbf{1}_{A_x(t)}(y),
\]
then
\[
 P_{xy}(t)=P_{yx}(t).
\]
This symmetry will play a crucial role in the proof.

How should we choose the rates at which
the balls shrink?
We would like the evolution of the balls
to reflect the distribution of the measure $\mu$.
To this end, we set
\[
 v_x(t)=\mu(A_x(t))^{1/p}
\]
and let the radii evolve according to
\[
 \frac{d}{dt}r_x(t)=-v_x(t)^2
 =-\mu(A_x(t))^{2/p}.
\]
Thus, roughly speaking, the more balls
$\mathcal{B}_x(t)$ intersects, as measured by $\mu$,
the faster it shrinks.

Let us see how this evolution is related to
the local Sobolev inequality
\eqref{eq: local Sobolev inequality revisited}.
We formally apply this inequality to
$f(y) := P_{xy}(t)$ for each
$x\in\operatorname{supp}\mu$ and $t\geq 0$.
Since 
$f = P_{x\cdot}(t) = \mathbf{1}_{A_x(t)}$ 
is an indicator function,
we have
\[
 \norm{P_{x\cdot}(t)}_{L^p(\mu)}
 =\mu(A_x(t))^{1/p}=v_x(t).
\]
Hence
\[
 2v_x(t)\norm{P_{x\cdot}(t)}_{L^p(\mu)}
 =2v_x(t)^2=-2\frac{d}{dt}r_x(t).
\]
Assuming that the radius $r_x(t)$ 
decreases from $R/2$ to zero as $t\to \infty$,
we obtain
\[
 2\int_0^\infty
 v_x(t)\norm{P_{x\cdot}(t)}_{L^p(\mu)}\,dt=R.
\]

Thus, multiplying the left-hand side of
\eqref{eq: local Sobolev inequality revisited}
for $f=P_{x\cdot}(t)$ by $2v_x(t)$
and integrating in $t$ and $x$, we obtain
\begin{align*}
 &\int_M\int_0^\infty
 2v_x(t)b(x)\norm{P_{x\cdot}(t)}_{L^p(\mu)}
 \,dt\,d\mu(x)\\
 &\qquad=\int_M b(x)
 \left(\int_0^\infty 2v_x(t)^2\,dt\right)d\mu(x)\\
 &\qquad=R\int_M b(x)\,d\mu(x).
\end{align*}
This is precisely the left-hand side of
the inequality we wish to prove.

Let us now perform the same operations on
the right-hand side of
\eqref{eq: local Sobolev inequality revisited}.
(Since $P_{x\cdot}(t)$ is an indicator function,
the following calculation is only formal.
In the actual proof, we will need to smooth it
before taking its spatial gradient.)
Interchanging the order of integration, we obtain
\begin{align*}
 &\int_M\int_0^\infty 2v_x(t)
 \left(\int_M |\nabla_y P_{xy}(t)|\,d\nu(y)\right)
 \,dt\,d\mu(x)\\
 &\qquad=
 \int_M\left(
 2\int_0^\infty\int_M
 v_x(t)|\nabla_y P_{xy}(t)|\,d\mu(x)\,dt
 \right)d\nu(y).
\end{align*}
The main difficulty is to estimate
the expression in parentheses on the right.
Here we reverse the roles of $x$ and $y$.
We fix $y\in M$ and average over all centers $x$.
Our goal is to show that
\[
 2\int_0^\infty\int_M
 v_x(t)|\nabla_y P_{xy}(t)|\,d\mu(x)\,dt
 \leq q\,\mu(B_g(y,R))^{1/q}.
\]

To get an intuitive understanding of the estimate,
let us temporarily ignore the spatial variation
of the radii, i.e., the term $\nabla r_y$.
Recall that $P_{xy}(t)$ changes from $1$ to $0$
when the two balls cease to intersect.
Since the sum of their radii decreases at the rate
\[
 -\frac{d}{dt}(r_x+r_y)=v_x^2+v_y^2,
\]
we formally have
\[
 -\partial_t P_{xy}
 \approx (v_x^2+v_y^2)|\nabla_y P_{xy}|.
\]
(Indeed, this can be seen by temporarily
replacing $P_{xy}$ by
\[
 K(r_x+r_y-d_g(x,y)),
\]
where $K$ is a smooth nondecreasing approximation
to the Heaviside function,
and using $|\nabla_y d_g(x,y)|=1$
at points where the distance function is smooth.)

The arithmetic-geometric mean inequality
$v_x^2+v_y^2\geq 2v_xv_y$
therefore suggests that\footnote{
For this formal calculation, we also assume that $v_y>0$.
The regularization in
\S\ref{subsection: proof of local Sobolev constants}
will ensure this positivity.
}
\begin{equation}
  \label{eq: differential inequality in motivation}
 2v_x|\nabla_y P_{xy}|
 \leq -\frac{1}{v_y}\partial_t P_{xy}.
\end{equation}
Now the symmetry of $P_{xy}$ comes into play.
Recall that $P_{yx}(t)$ is the indicator function
of $A_y(t)$ evaluated at $x$ and that
$v_y(t)=\mu(A_y(t))^{1/p}$.
Hence
\[
 \int_M P_{xy}(t)\,d\mu(x)
 =\int_M P_{yx}(t)\,d\mu(x)
 =\mu(A_y(t))
 =v_y(t)^p.
\]

Integrating the above inequality 
\eqref{eq: differential inequality in motivation}
in $x$
and using $q=p/(p-1)$, we formally obtain
\begin{align*}
 2\int_M v_x|\nabla_y P_{xy}|\,d\mu(x)
 &\leq -\frac{1}{v_y}\frac{d}{dt}
 \int_M P_{xy}\,d\mu(x)
 =-\frac{1}{v_y}\frac{d}{dt}v_y^p
 =-p v_y^{p-2}\frac{dv_y}{dt}
 =-q\frac{d}{dt}v_y^{p-1}.
\end{align*}
Integrating in time, we obtain
\begin{align*}
 2\int_0^\infty\int_M
 v_x|\nabla_y P_{xy}|\,d\mu(x)\,dt
 &\leq qv_y(0)^{p-1}\\
 &=q\mu(B_g(y,R))^{1/q}.
\end{align*}
This is precisely the estimate we need.
Integrating this estimate with respect to $\nu$
gives the desired upper bound
\[
 q\int_M\mu(B_g(y,R))^{1/q}\,d\nu(y).
\]

Of course, the radii vary from point to point,
and we cannot simply ignore $\nabla r_y$.
Taking this term into account gives rise to
an additional term after integration in $x$.
A key observation in the proof below is that
the integral of this additional term in time
is nonpositive.
Thus we recover the desired estimate
after integration in both $x$ and $t$,
without any loss in the constant.

\subsection{Preliminaries}
\label{subsection: preliminaries}

We prepare two elementary lemmas.
The first one allows us to replace the distance
function $d_g(x,y)$ by a smooth function.
It is important for our argument that the approximation
is from above and is $1$-Lipschitz in each variable.

\begin{lemma}[Smooth approximation of the distance function]
 \label{lemma: smooth approximation of the distance function}
 Let $(M,g)$ be a closed connected Riemannian manifold.
 For every $\varepsilon>0$, there exists a smooth function
 \[
  D\colon M\times M\to\mathbb{R}
 \]
 satisfying the following three conditions.
 \begin{align}
  &D(x,y)=D(y,x),
  \tag{D1}\\
  &d_g(x,y)\leq D(x,y)\leq d_g(x,y)+\varepsilon,
  \tag{D2}\\
  &|\nabla_x D(x,y)|,\ |\nabla_y D(x,y)|\leq 1.
  \tag{D3}
 \end{align}
\end{lemma}

\begin{proof}
 Let $\delta>0$.
 We first construct a smooth function
 $F\colon M\times M\to\mathbb{R}$ satisfying
 \[
  |F-d_g|\leq\delta,\qquad
  |\nabla_x F|,\ |\nabla_y F|\leq 1+\delta.
 \]

 Take a finite covering of $M\times M$
 by product coordinate charts $U_i\times V_i$
 and a smooth partition of unity $\{\varphi_i\}$
 subordinate to this covering.
 We choose the coordinate charts sufficiently small
 so that, in each of $U_i$ and $V_i$, we have
 \[
  |\xi|_{g_z}\leq (1+\delta/2)|\xi|_{g_{z'}}
 \]
 for any two points $z,z'$ in the same coordinate
 chart and any vector $\xi\in\mathbb{R}^n$.
 Here we identify tangent spaces with
 $\mathbb{R}^n$ by means of the coordinates,
 where $n=\dim M$.

 On a neighborhood of $\operatorname{supp}\varphi_i$,
 let $d_i$ be a smooth approximation of $d_g$
 obtained by convolution with a standard mollifier
 in the product coordinates.
We claim that
\[
 |\nabla_x d_i|,\ |\nabla_y d_i|\leq 1+\delta/2.
\]
To see this, fix $(x,y)$ in this neighborhood and
$\xi\in\mathbb{R}^n$.
For every shift $(u,v)$ in the support of the
mollifier and all sufficiently small $s$,
\begin{align*}
 &|d_g(x-u+s\xi,y-v)-d_g(x-u,y-v)|\\
 &\qquad\leq d_g(x-u+s\xi,x-u)
 \leq (1+\delta/2)|s|\,|\xi|_{g_x}.
\end{align*}
The last inequality follows by estimating the length
of the coordinate line segment from $x-u$ to $x-u+s\xi$
using the above comparison of norms.
We average against the mollifier, divide by $|s|$ and
let $s\to 0$ to get the bound for $|\nabla_x d_i|$.
The same argument applies to $|\nabla_y d_i|$.

 Set
 \[
  F=\sum_i\varphi_i d_i.
 \]
 Since $\sum_i\nabla_x\varphi_i=0$, we have
 \[
  \nabla_x F
  =\sum_i\varphi_i\nabla_x d_i
  +\sum_i(d_i-d_g)\nabla_x\varphi_i,
 \]
 and similarly for $\nabla_y F$.
 Hence, by taking the mollification parameters
 sufficiently small, we obtain
 \[
  |F-d_g|\leq\delta,\qquad
  |\nabla_x F|,\ |\nabla_y F|\leq 1+\delta.
 \]

 Finally, set
 \[
  D_0(x,y)=\frac{F(x,y)+F(y,x)}{2(1+\delta)}.
 \]
 Then $D_0$ satisfies {\rm (D1)} and {\rm (D3)}.
 By taking $\delta>0$
 sufficiently small, we also have
 \[
  |D_0-d_g|\leq\varepsilon/2.
 \]
 Therefore $D:=D_0+\varepsilon/2$
 satisfies all the required conditions.
\end{proof}

In \S \ref{subsection: motivation},
 we used the arithmetic-geometric
mean inequality to derive
\eqref{eq: differential inequality in motivation},
ignoring the spatial variation of the radii.
To take this variation into account,
we use the following refinement of the
arithmetic-geometric mean inequality.

\begin{lemma}[A refined arithmetic-geometric mean inequality]
 \label{lemma: refined arithmetic-geometric mean inequality}
 Let $V$ be a real inner product space.
 Let $w,e\in V$ with $|e|\leq 1$.
 Then, for any $a,b>0$, we have
 \[
  2a|w-e|
  \leq \frac{a^2+b^2}{b}
  +2b\langle w,w-e\rangle.
 \]
\end{lemma}

\begin{proof}
 By the arithmetic-geometric mean inequality,
 \[
  2a|w-e|
  \leq \frac{a^2}{b}+b|w-e|^2.
 \]
 On the other hand,
 \[
  |w-e|^2
  =2\langle w,w-e\rangle+|e|^2-|w|^2
  \leq 1+2\langle w,w-e\rangle.
 \]
 Combining these two inequalities gives the result.
\end{proof}

Notice that, when $w=0$ and $|e|=1$,
the above inequality reduces to the usual
arithmetic-geometric mean inequality.
In our application, we will take
\[
 w=\nabla r_y,\qquad e=\nabla_y D(x,y).
\]
The term $2b\langle w,w-e\rangle$
will give rise to the correction term
mentioned at the end of 
\S \ref{subsection: motivation}.

\subsection{Proof of Theorem~\ref{theorem: local Sobolev constants}}
\label{subsection: proof of local Sobolev constants}

For each sufficiently small $\varepsilon>0$,
we will construct a family of test functions
\[
 f_{x,t}\in C_c^1(B_g(x,R))
 \qquad (x\in M,\ t\geq 0).
\]
The functions $f_{x,t}(y)$ and $\nabla_y f_{x,t}(y)$
will be jointly continuous in $(x,t,y)$.

We will apply the local Sobolev inequality
\eqref{eq: local Sobolev inequality revisited}
to $f_{x,t}$ and integrate in $t$ and $x$.
This leads us to consider the following two quantities.
\begin{align*}
 I_\varepsilon(x)
 &=\int_0^\infty \norm{f_{x,t}}_{L^p(\mu)}\,dt,\\
 J_\varepsilon(y)
 &=\int_0^\infty\int_M
 |\nabla_y f_{x,t}(y)|\,d\mu(x)\,dt.
\end{align*}
In the first integral we fix the center $x$.
In the second we fix the point $y$ at which
the gradient is evaluated and average over all centers $x$.

To see why we consider these two quantities,
recall that the local Sobolev inequality
\eqref{eq: local Sobolev inequality revisited} gives
\[
 b(x)\norm{f_{x,t}}_{L^p(\mu)}
 \leq \int_M |\nabla_y f_{x,t}(y)|\,d\nu(y)
\]
for every $x\in\operatorname{supp}\mu$ and $t\geq 0$.
Integrating this inequality in $t$ and $x$
and interchanging the order of integration
on the right-hand side by Tonelli's theorem,
we obtain
\begin{align*}
 \int_M b(x)I_\varepsilon(x)\,d\mu(x)
 &=\int_M\int_0^\infty
 b(x)\norm{f_{x,t}}_{L^p(\mu)}\,dt\,d\mu(x)\\
 &\leq\int_M\int_0^\infty\int_M
 |\nabla_y f_{x,t}(y)|\,d\nu(y)\,dt\,d\mu(x)\\
 &=\int_M J_\varepsilon(y)\,d\nu(y).
\end{align*}

Our aim is therefore to choose the test functions so that
\begin{align}
 J_\varepsilon(y)
 &\leq q\,\mu(B_g(y,R))^{1/q}
 &&(y\in M),
 \label{eq: gradient bound for the test functions}\\
 \lim_{\varepsilon\to 0} I_\varepsilon(x)
 &=R
 &&(x\in\operatorname{supp}\mu).
 \label{eq: limit of the norms of the test functions}
\end{align}
We construct the test functions in Step~1
and prove these two estimates in Steps~2 and~3,
respectively.

\medskip
\noindent
\textbf{Step 1. Construction of the test functions.}
Fix $0<\varepsilon<\min\{1,R/2\}$.
Let $D\colon M\times M\to \mathbb{R}$ be 
a smooth function given by
Lemma~\ref{lemma: smooth approximation of the distance function}
for this $\varepsilon$.
Take a smooth nondecreasing function
$K\colon\mathbb{R}\to[0,1]$ such that
\[
 K(s)=0\quad(s\leq\varepsilon),\qquad
 K(s)=1\quad(s\geq 2\varepsilon).
\]
We suppress the dependence of $D$, $K$ and the functions
below on $\varepsilon$.

Let $r(t,x)$ be a real-valued function of
$t\in[0,\infty)$ and $x\in M$.
We write $r_x(t)=r(t,x)$ and set
\begin{align*}
 h_{xy}(t)&=r_x(t)+r_y(t)-D(x,y),\\
 P_{xy}(t)&=K(h_{xy}(t)),\\
 v_x(t)&=\left(\varepsilon+
 \int_M P_{xy}(t)\,d\mu(y)\right)^{1/p}.
\end{align*}
We think of $r_x(t)$ as the radius of a ball centered at $x$.
As long as the radii are positive, $P_{xy}$ describes
whether the balls centered at $x$ and $y$ intersect,
up to a small error.
Indeed, by {\rm (D2)},
\[
 P_{xy}=0\quad\text{if }r_x+r_y\leq d_g(x,y),\qquad
 P_{xy}=1\quad\text{if }r_x+r_y\geq d_g(x,y)+3\varepsilon.
\]
Also, $P_{xy}=P_{yx}$ by {\rm (D1)}.
We have added $\varepsilon$ in the definition of $v_x$
so that $v_x>0$.

We seek a family of functions $r_x(t)$, $x\in M$,
satisfying the following evolution equation
\begin{equation}
 \label{eq: evolution of the radii}
 \frac{d}{dt}r_x(t)=-v_x(t)^2,\qquad r_x(0)=R/2.
\end{equation}
We allow $r_x(t)$ to become negative.
We will see below that the function $y\mapsto P_{xy}(t)$ vanishes
by the time $r_x(t)$ reaches zero.

We first show that \eqref{eq: evolution of the radii}
has a unique global solution in $C^1(M)$.
The right-hand side is Lipschitz on bounded subsets
of the Banach space $C^1(M)$.
Indeed, $K$ is smooth and integration in $y$
against $\mu$ is a bounded linear map
from $C^1(M\times M)$ to $C^1(M)$.
Moreover, since
\[
 \varepsilon\leq
 \varepsilon+\int_M P_{xy}\,d\mu(y)
 \leq 1+\varepsilon,
\]
we have only to consider the function $s\mapsto s^{2/p}$
on the interval $[\varepsilon,1+\varepsilon]$,
where it is smooth.
The Picard theorem therefore gives
a unique local solution.

We claim that, as long as the solution exists,
\begin{equation}
 \label{eq: Lipschitz bound for the radii}
 |r_x(t)-r_z(t)|\leq d_g(x,z)
 \qquad(x,z\in M).
\end{equation}
Indeed, suppose that $r_x-r_z\geq d_g(x,z)$
at some time.
By {\rm (D3)}, for every $y\in M$ we have
\[
 h_{xy}-h_{zy}
 =r_x-r_z-\bigl(D(x,y)-D(z,y)\bigr)\geq 0.
\]
Since $K$ is nondecreasing, we have $P_{xy}\geq P_{zy}$
and hence $v_x\geq v_z$.
It follows that
\[
 \frac{d}{dt}(r_x-r_z)=-v_x^2+v_z^2\leq 0
 \quad\text{whenever }r_x-r_z\geq d_g(x,z).
\]
Since $r_x(0)-r_z(0)=0$, the difference $r_x-r_z$
can never exceed $d_g(x,z)$.\footnote{
Here we use the following elementary observation
with $F(t)=r_x(t)-r_z(t)-d_g(x,z)$.
Let $F\colon[0,T]\to\mathbb{R}$ be a $C^1$ function
satisfying $F(0)\leq 0$ and
$F'(t)\leq 0$ whenever $F(t)\geq 0$.
Then $F(t)\leq 0$ for all $t\in[0,T]$.
Indeed, setting $F_+=\max\{F,0\}$, we have
\[
 \frac{d}{dt}F_+(t)^2=2F_+(t)F'(t)\leq 0.
\]
Since $F_+(0)=0$, the conclusion follows.
}
Interchanging $x$ and $z$ proves
\eqref{eq: Lipschitz bound for the radii}.

Writing $\nabla r_x(t)$ for the gradient of $r(t,\cdot)$
at $x$, we thus have $|\nabla r_x(t)|\leq 1$.
Moreover, since $\mu(M)=1$ and $0\leq P_{xy}\leq 1$,
\[
 \varepsilon^{2/p}\leq -\frac{d}{dt}r_x(t)
 \leq (1+\varepsilon)^{2/p}.
\]
Thus the $C^1$ norm of $r(t,\cdot)$ stays bounded
on every bounded time interval.
The solution therefore extends to all $t\geq 0$.
Thus we obtain a unique global solution
\[
 r\in C^1\bigl([0,\infty),C^1(M)\bigr).
\]
In particular, $r(t,x)$ is continuously differentiable
in $(t,x)$.
Moreover, the mixed derivative
$\partial_t\nabla_x r$ exists and is continuous,
and we have
\[
 \partial_t\nabla_x r=\nabla_x\partial_t r.
\]

We now define our test functions by
\[
 f_{x,t}(y)=2v_x(t)P_{xy}(t).
\]
(In \S\ref{subsection: motivation}, we formally applied
the local Sobolev inequality to $P_{x\cdot}(t)$
and then multiplied both sides by $2v_x(t)$.
Here, for convenience, we incorporate this factor
into the test function itself.)
To see the reason for the factor $2v_x(t)$, 
fix $x\in\operatorname{supp}\mu$ and
write
\[
 \norm{f_{x,t}}_{L^p(\mu)}
 =2v_x(t)\norm{P_{x\cdot}(t)}_{L^p(\mu)}.
\]
If we replace $\norm{P_{x\cdot}(t)}_{L^p(\mu)}$ by $v_x(t)$
on the right, we get $2v_x(t)^2=-2\partial_t r_x(t)$.
Let $T$ be the time at which $r_x(T)=0$.
As we will see below, $f_{x,t}$ vanishes
for all $t\geq T$.
Hence the above replacement leads us to expect that
\begin{align*}
 I_\varepsilon(x)
 &=2\int_0^T v_x(t)
 \norm{P_{x\cdot}(t)}_{L^p(\mu)}\,dt\\
 &\approx 2\int_0^T v_x(t)^2\,dt\\
 &=-2\int_0^T \frac{d}{dt}r_x(t)\,dt
 =R.
\end{align*}
This explains why we expect
\eqref{eq: limit of the norms of the test functions}
to hold.
The error in this replacement comes from two sources.
We have added $\varepsilon$ in the definition of $v_x$,
and $P_{xy}^p$ may differ from $P_{xy}$ where $0<P_{xy}<1$.
We will estimate this error in Step~3.

We now check the support condition for every $x\in M$.
Note that
$r_x,r_y\leq R/2$ and $D(x,y)\geq d_g(x,y)$.
Hence $h_{xy}\leq R-d_g(x,y)$, so that
\[
 \operatorname{supp}f_{x,t}
 \subset\{y\in M\mid d_g(x,y)\leq R-\varepsilon\}
 \subset B_g(x,R).
\]
Thus $f_{x,t}\in C_c^1(B_g(x,R))$.
Moreover, it follows from the regularity of $r$
that both $f_{x,t}(y)$ and $\nabla_y f_{x,t}(y)$
are jointly continuous in $(x,t,y)$.
Also, by \eqref{eq: Lipschitz bound for the radii},
\[
 h_{xy}\leq r_x+r_y-d_g(x,y)\leq 2r_x.
\]
Consequently, once $r_x$ reaches zero,
$f_{x,t}$ vanishes identically for all subsequent times.

\medskip
\noindent
\textbf{Step 2. Estimating the gradients.}
Fix $y\in M$.
Our goal is to prove
\eqref{eq: gradient bound for the test functions}.
Since $v_x(t)$ is independent of $y$, we have
\[
 J_\varepsilon(y)
 =2\int_0^\infty\int_M
 v_x(t)|\nabla_y P_{xy}(t)|\,d\mu(x)\,dt.
\]
We will estimate the spatial gradient of $P_{xy}$
in terms of its time derivative.
We often omit the time variable $t$ below.

By \eqref{eq: evolution of the radii},
\begin{align*}
 -\partial_t P_{xy}
 &=K'(h_{xy})(v_x^2+v_y^2),\\
 \nabla_y P_{xy}
 &=K'(h_{xy})(\nabla r_y-\nabla_y D(x,y)).
\end{align*}
We apply
Lemma~\ref{lemma: refined arithmetic-geometric mean inequality}
with
\[
 a=v_x,\quad b=v_y,\quad
 w=\nabla r_y,\quad e=\nabla_y D(x,y).
\]
Here $|e|\leq 1$ by {\rm (D3)}.
Multiplying the resulting inequality by $K'(h_{xy})\geq 0$,
we obtain
\begin{equation}
 \label{eq: corrected differential inequality}
 2v_x|\nabla_y P_{xy}|
 \leq -\frac{1}{v_y}\partial_t P_{xy}
 +2v_y\langle\nabla r_y,\nabla_y P_{xy}\rangle.
\end{equation}

This is the rigorous counterpart of
\eqref{eq: differential inequality in motivation}
in \S\ref{subsection: motivation}.
The additional term accounts for the spatial variation
of the radii.
To see how to handle it, we integrate in $x$.
By symmetry,
\[
 \int_M P_{xy}\,d\mu(x)
 =\int_M P_{yx}\,d\mu(x)
 =v_y^p-\varepsilon.
\]
Since $r$ is $C^1$ in time with values in $C^1(M)$,
we may differentiate this identity in both $t$ and $y$
under the integral sign.
It follows from \eqref{eq: corrected differential inequality}
that
\[
 2\int_M v_x|\nabla_y P_{xy}|\,d\mu(x)
 \leq -\frac{1}{v_y}\partial_t(v_y^p)
 +2v_y\langle\nabla r_y,\nabla(v_y^p)\rangle.
\]

We now rewrite both terms on the right
using time derivatives.
Since $q=p/(p-1)$, the first term is
\[
 -\frac{1}{v_y}\partial_t(v_y^p)
 =-p v_y^{p-2}\partial_t v_y
 =-q\,\partial_t(v_y^{p-1}).
\]
For the second term, the key observation is that
\eqref{eq: evolution of the radii} gives
\[
 2v_y\nabla(v_y^p)
 =p v_y^{p-1}\nabla(v_y^2)
 =-p v_y^{p-1}\partial_t\nabla r_y.
\]
Taking the inner product with $\nabla r_y$, we obtain
\[
 2v_y\langle\nabla r_y,\nabla(v_y^p)\rangle
 =-\frac p2 v_y^{p-1}\partial_t|\nabla r_y|^2.
\]

Although this last expression may have either sign,
its integral over $[0,T]$ is nonpositive for every $T>0$.
Indeed, $\nabla r_y(0)=0$ since the initial radii
are constant.
Moreover, both $r_y$ and $r_x$ decrease in time,
so $P_{yx}=K(r_y+r_x-D(y,x))$ is nonincreasing for each $x$.
Hence $v_y$ is also nonincreasing.
Integration by parts now gives
\begin{align*}
 -\int_0^T v_y^{p-1}\partial_t|\nabla r_y|^2\,dt
 &=-v_y(T)^{p-1}|\nabla r_y(T)|^2\\
 &\quad+\int_0^T |\nabla r_y|^2
 \partial_t(v_y^{p-1})\,dt
 \leq 0.
\end{align*}
We therefore obtain
\[
 2\int_0^T\int_M v_x|\nabla_y P_{xy}|\,d\mu(x)\,dt
 \leq q\bigl(v_y(0)^{p-1}-v_y(T)^{p-1}\bigr).
\]

Let us estimate the right-hand side.
Recall that we have fixed $y\in M$.
Since the function $x\mapsto P_{yx}(0)$
takes values in $[0,1]$ and is supported
in $B_g(y,R)$, we have
\[
 v_y(0)^p
 =\varepsilon+\int_M P_{yx}(0)\,d\mu(x)
 \leq\varepsilon+\mu(B_g(y,R)).
\]
The additional $\varepsilon$ on the right-hand side
can be absorbed by the term $v_y(T)^{p-1}$.
Indeed, since $v_y(T)^p\geq\varepsilon$
and $(p-1)/p=1/q$, we have
\begin{align*}
 v_y(0)^{p-1}-v_y(T)^{p-1}
 &\leq \bigl(\varepsilon+\mu(B_g(y,R))\bigr)^{1/q}
       -\varepsilon^{1/q}\\
 &\leq \mu(B_g(y,R))^{1/q},
\end{align*}
where the last inequality follows from the subadditivity
of $s\mapsto s^{1/q}$ on $[0,\infty)$.
Letting $T\to\infty$ proves
\eqref{eq: gradient bound for the test functions}.

\medskip
\noindent
\textbf{Step 3. Estimating the $L^p$ norms.}
We now fix $x\in\operatorname{supp}\mu$ and prove
\eqref{eq: limit of the norms of the test functions}.
Set
\[
 N_x(t)=\norm{P_{x\cdot}(t)}_{L^p(\mu)}
 =\left(\int_M P_{xy}(t)^p\,d\mu(y)\right)^{1/p}.
\]
Let $T=T(x,\varepsilon)$ be the time at which $r_x(T)=0$.
Such a time exists since $-\partial_t r_x\geq\varepsilon^{2/p}$.
By Step~1, $f_{x,t}$ vanishes for $t\geq T$.
Hence
\[
 I_\varepsilon(x)=2\int_0^T v_x N_x\,dt.
\]
On the other hand, the evolution equation gives
\[
 2\int_0^T v_x^2\,dt=2\bigl(r_x(0)-r_x(T)\bigr)=R.
\]
Thus we need to estimate the error in replacing
$N_x$ by $v_x$ in the first integral.

It is easier to compare their $p$-th powers.
By definition,
\[
 v_x^p-N_x^p
 =\varepsilon+\int_M (P_{xy}-P_{xy}^p)\,d\mu(y).
\]
Since $p>1$ and $0\leq P_{xy}\leq 1$,
we have $P_{xy}^p\leq P_{xy}$ and hence
$0\leq N_x\leq v_x$.
The integrand vanishes whenever $P_{xy}$ is either
zero or one.
Thus, for each $y$, it contributes only while $h_{xy}$
passes through the interval $(\varepsilon,2\varepsilon)$.

Even if $h_{xy}$ spends a long time in this interval,
the decrease in $r_x$ during this time is at most
$\varepsilon$.
Since
\[
 -\partial_t h_{xy}=v_x^2+v_y^2\geq v_x^2,
\]
we have
\begin{align*}
 \int_0^T v_x^2(P_{xy}-P_{xy}^p)\,dt
 &\leq \int_{\{0<t<T\,\mid\,\varepsilon<h_{xy}(t)<2\varepsilon\}}
 (-\partial_t h_{xy})\,dt\\
 &\leq \varepsilon.
\end{align*}
The last inequality follows because $h_{xy}$ is decreasing
and the interval has length $\varepsilon$.
Integrating in $y$ and using $\mu(M)=1$, we obtain
\begin{equation}
 \label{eq: transition layer estimate}
 \int_0^T v_x^2(v_x^p-N_x^p)\,dt
 \leq \varepsilon\int_0^T v_x^2\,dt+\varepsilon
 =\varepsilon(R/2+1).
\end{equation}

To pass from this estimate to the desired one, write
\[
 R-I_\varepsilon(x)
 =2\int_0^T v_x^2
 \left(1-\frac{N_x}{v_x}\right)dt.
\]
To control the ratio $N_x/v_x$ as $\varepsilon\to 0$,
we need a positive lower bound for $v_x$
independent of $\varepsilon$.
Such a bound is available as long as $r_x$
stays away from zero.

Fix $0<a<R/2$ and let $T_a$ be the time
at which $r_x(T_a)=a$.
Suppose that $\varepsilon<a/2$.
For $0\leq t\leq T_a$ and $y\in B_g(x,a/4)$,
we have, by \eqref{eq: Lipschitz bound for the radii}
and {\rm (D2)},
\[
 h_{xy}\geq 2r_x-2d_g(x,y)-\varepsilon
 \geq 2a-a/2-\varepsilon\geq 2\varepsilon.
\]
Hence $P_{xy}=1$ for all such $y$, and therefore
\[
 v_x^p\geq c:=\mu(B_g(x,a/4))>0
 \qquad(0\leq t\leq T_a).
\]
Here we have used $x\in\operatorname{supp}\mu$.
In particular, $c$ is independent of $\varepsilon$.

Since $0\leq N_x/v_x\leq 1$, on $[0,T_a]$ we have
\[
 1-\frac{N_x}{v_x}
 \leq 1-\left(\frac{N_x}{v_x}\right)^p
 =\frac{v_x^p-N_x^p}{v_x^p}
 \leq \frac{v_x^p-N_x^p}{c}.
\]
On the remaining interval $[T_a,T]$,
we simply use $1-N_x/v_x\leq 1$.
Since the radius $r_x$ decreases from $a$ to zero
on this interval, it follows from
\eqref{eq: evolution of the radii} that
\[
 \int_{T_a}^T v_x^2\,dt
 =-\int_{T_a}^T \frac{d}{dt}r_x(t)\,dt
 =r_x(T_a)-r_x(T)=a.
\]
Combining these observations with
\eqref{eq: transition layer estimate}, we obtain
\begin{align*}
 0\leq R-I_\varepsilon(x)
 &\leq \frac{2}{c}\int_0^{T_a}v_x^2(v_x^p-N_x^p)\,dt
      +2\int_{T_a}^T v_x^2\,dt\\
 &\leq \frac{2\varepsilon}{c}(R/2+1)+2a.
\end{align*}
Letting first $\varepsilon\to 0$ and then $a\to 0$
proves 
\eqref{eq: limit of the norms of the test functions}.

\medskip
\noindent
\textbf{Step 4. Completion of the proof.}
We now return to the argument outlined
at the beginning of this subsection.

For every $x\in\operatorname{supp}\mu$ and $t\geq 0$,
we apply \eqref{eq: local Sobolev inequality revisited}
to the test function $f_{x,t}$ constructed in Step~1.
This gives
\[
 b(x)\norm{f_{x,t}}_{L^p(\mu)}
 \leq\int_M|\nabla_y f_{x,t}(y)|\,d\nu(y).
\]
Integrating in $t$ and $x$ and using Tonelli's theorem
and Step~2, we obtain
\begin{align*}
 \int_M b(x)I_\varepsilon(x)\,d\mu(x)
 &\leq\int_M J_\varepsilon(y)\,d\nu(y)\\
 &\leq q\int_M\mu(B_g(y,R))^{1/q}\,d\nu(y).
\end{align*}
By Step~3, $I_\varepsilon(x)\to R$ for every
$x\in\operatorname{supp}\mu$.
Taking any sequence $\varepsilon_j\downarrow 0$
and applying Fatou's lemma, we conclude that
\begin{align*}
 R\int_M b(x)\,d\mu(x)
 &\leq \liminf_{j\to\infty}
 \int_M b(x)I_{\varepsilon_j}(x)\,d\mu(x)\\
 &\leq q\int_M\mu(B_g(y,R))^{1/q}\,d\nu(y).
\end{align*}
This completes the proof of
Theorem~\ref{theorem: local Sobolev constants}.
\qed

\section{Proof of Theorem
\ref{theorem: Sobolev inequality on the universal cover}}
\label{section: proof of theorem: Sobolev inequality on the universal cover}

Here we prove
Theorem~\ref{theorem: Sobolev inequality on the universal cover}.
Let $(M,g)$ be a closed connected iso-enlargeable
Riemannian manifold of dimension $n\geq 2$.
Let $\pi\colon\widetilde{M}\to M$ be the universal covering
and set $\tilde{g}=\pi^*g$ and $p=n/(n-1)$.\footnote{
The assumption $n\geq 2$ allows us to avoid treating
the endpoint case $p=\infty$ separately.
The geometric argument in
Lemma~\ref{lemma: local degree inequality}
works without change in dimension one.
}
We would like to find a Borel probability measure $\mu$ on $M$,
absolutely continuous with respect to the Riemannian volume measure 
$dv_g$, such that
\begin{equation}
 \label{eq: Sobolev inequality on the universal cover revisited}
 n\omega_n^{1/n}
 \left(\int_{\widetilde{M}} |f|^p\,d\tilde{\mu}\right)^{1/p}
 \leq
 \int_{\widetilde{M}} |\nabla_{\tilde{g}}f|\,d\tilde{\nu}_g
\end{equation}
for every $f\in C_c^1(\widetilde{M})$.
Here, as in \eqref{eq: definition of nu}, we set
\[
 \theta_g=\left(\frac{d\mu}{dv_g}\right)^{1/p},
 \qquad d\nu_g=\theta_g\,dv_g,
\]
and $\tilde{\mu}$ and $\tilde{\nu}_g$ 
are the lifts of $\mu$ and
$\nu_g$ to the universal cover $\tilde{M}$, 
respectively.
As we observed after the statement of
Theorem~\ref{theorem: Sobolev inequality on the universal cover},
both sides of
\eqref{eq: Sobolev inequality on the universal cover revisited}
are conformally invariant.
Hence the same $\mu$ works for every metric
in the conformal class of $g$.

\subsection{Motivation}
\label{subsection: motivation for the Sobolev inequality}

How can we find a \emph{single} probability measure $\mu$
for which
\eqref{eq: Sobolev inequality on the universal cover revisited}
holds for \emph{all} test functions on $\widetilde{M}$?
To explain our approach, let us first recall a related
problem in dimension theory.
Logically, the readers may skip this subsection.

In 
\cite[\S 6]{GuthSystolic}, Guth explained how
the systolic inequality is related to 
Szpilrajn's theorem \cite{Szpilrajn}
 in topological dimension theory.
We would like to pursue this analogy a little further
by combining Szpilrajn's theorem with Frostman's lemma.

Let $X$ be a compact metrizable space of finite
topological dimension $m\geq 1$.
For every metric $d$ compatible with the topology of $X$,
Szpilrajn's theorem gives $\mathcal{H}^m(X,d)>0$,
where $\mathcal{H}^m$ denotes the $m$-dimensional
Hausdorff measure.
By Frostman's lemma \cite[Theorem~8.17]{Mat95},
there exist a Borel probability measure $\lambda$ on $X$
and a constant $C>0$ such that
\begin{equation}
  \label{eq: Frostman lemma}
 \lambda(B_d(x,r))\leq Cr^m
 \qquad (x\in X,\ r>0).
\end{equation}
Both $\lambda$ and $C$ may depend on $d$,
but the exponent $m$ is determined by the topology of $X$.

We may view this argument as a way of translating
the topological complexity of $X$ into a quantitative
statement about the distribution of mass on $X$.
Indeed, whatever compatible metric we choose,
we can distribute a unit mass over $X$ in such a way
that no ball of radius $r$ carries more than $Cr^m$
of the mass.
The same number $m$ that measures the topological
complexity of $X$ now controls the concentration
of mass in small balls.

Theorem~\ref{theorem: Sobolev inequality on the universal cover}
admits a similar interpretation.
Here again we translate the topological complexity
of a space into a quantitative property of
a probability measure on it.
In the present setting, the topological complexity of $M$
is expressed by its iso-enlargeability.
This assumption guarantees that we can distribute
a unit mass over $M$ in such a way that
the resulting probability measure $\mu$ satisfies
the Sobolev inequality
\eqref{eq: Sobolev inequality on the universal cover revisited}.

Thus iso-enlargeability plays the role of
the dimension assumption on $X$,
and the Sobolev inequality takes the place of
the estimate for balls
\eqref{eq: Frostman lemma}.
In our case, even the constant is prescribed
and coincides with the sharp constant
in the Euclidean Sobolev inequality.

The analogy extends to the proofs as well.
To explain our approach to
Theorem~\ref{theorem: Sobolev inequality on the universal cover},
let us first recall the main idea behind
Howroyd's proof of Frostman's lemma
for compact metric spaces
\cite{How95}, as presented in Mattila's book
\cite[\S\S 8.14--8.17]{Mat95}.

How does one find a single measure that works for all balls?
Fix $C>0$.
If $\lambda$ satisfies the estimate for balls
\eqref{eq: Frostman lemma},
then for every
finite family of open balls $B_i=B_d(x_i,r_i)$
and nonnegative weights $a_i$ we have
\begin{equation}
  \label{eq: pointwise estimate for Frostman lemma}
 \min_{x\in X}\sum_i a_i
 \bigl(\mathbf{1}_{B_i}(x)-Cr_i^m\bigr)\leq 0.
\end{equation}
Indeed, the integral of the sum with respect to $\lambda$
is nonpositive.\footnote{
To see the connection with weighted covers, set
$w(x)=\sum_i a_i\mathbf{1}_{B_i}(x)$.
The above pointwise estimate 
\eqref{eq: pointwise estimate for Frostman lemma}
can be rewritten as
\[
 \min_{x\in X}w(x)\leq C\sum_i a_i r_i^m.
\]
Its validity for all finite families of balls
and nonnegative weights is equivalent to the assertion
that every weighted cover of $X$
(i.e., $w\geq 1$ on $X$)
has cost $\sum_i a_i r_i^m\geq 1/C$.
Indeed, one implication is immediate.
For the other, if $\min_X w>0$,
we divide all the weights by $\min_X w$
and apply the lower bound for the cost.
}

The key observation is that the converse also holds.
Namely, in order to construct $\lambda$,
it suffices to show that, for every finite family
of balls $B_i$ and nonnegative weights $a_i$,
there exists a point $x\in X$ such that
\begin{equation}
  \label{eq: pointwise estimate for Frostman lemma revisited}
 \sum_i a_i
 \bigl(\mathbf{1}_{B_i}(x)-Cr_i^m\bigr)\leq 0.
\end{equation}
To see this, replace each $\mathbf{1}_{B_i}$ by a continuous
function $u_i$ with $0\leq u_i\leq\mathbf{1}_{B_i}$.
The collection of all finite sums of the form
\[
 \sum_i a_i(u_i-Cr_i^m)
\]
forms a convex cone in $C(X)$
containing no strictly positive function.
Separating this cone from 
the open cone of strictly positive
functions by the Hahn--Banach theorem 
and applying the Riesz
representation theorem, we obtain a probability measure
$\lambda$ satisfying $\int_X u_i\,d\lambda\leq Cr_i^m$
for all such $u_i$.
Since $B_i$ is open, we can find a sequence of
nonnegative continuous functions on $X$
converging monotonically from below to
$\mathbf{1}_{B_i}$.
Hence, by the monotone convergence theorem,
we also obtain $\lambda(B_i)\leq Cr_i^m$.

Notice that the point $x$ satisfying 
\eqref{eq: pointwise estimate for Frostman lemma revisited}
may depend on
the finite family of balls and their weights,
whereas the resulting measure $\lambda$
works for all balls simultaneously.
It remains to show that the assumption
$\mathcal{H}^m(X,d)>0$ implies
\eqref{eq: pointwise estimate for Frostman lemma}
for some constant $C>0$.
This is done by studying weighted Hausdorff measures.
We shall not go into this part of the proof here.

Let us return to our main problem
\eqref{eq: Sobolev inequality on the universal cover revisited}.
At first sight there is a difficulty in applying the same idea
because the two measures $\mu$ and $\nu_g$ are related
in a nonlinear way.
To overcome this difficulty, we use $L^p$ duality.
Let $f\in C_c^1(\widetilde{M})$ be nonnegative.
Since $d\mu=\theta_g^p\,dv_g$ and $1/p+1/n=1$, we have
\[
 \begin{aligned}
  \omega_n^{1/n}
  \left(\int_{\widetilde{M}} f^p\,d\tilde{\mu}\right)^{1/p}
  &=\omega_n^{1/n}
  \bigl\|f\cdot(\theta_g\circ\pi)\bigr\|_{L^p(dv_{\tilde{g}})}\\
  &=\sup_\psi \int_{\widetilde{M}} f\psi\,d\tilde{\nu}_g,
 \end{aligned}
\]
where the supremum is taken over all nonnegative
$\psi\in C_c(\widetilde{M})$ satisfying
$\int_{\widetilde{M}}\psi^n\,dv_{\tilde{g}}\leq\omega_n$.
(Here $dv_{\tilde{g}}$ is the 
Riemannian volume measure of 
$\tilde{g}$.)
Hence \eqref{eq: Sobolev inequality on the universal cover revisited}
for this $f$ is equivalent to
\[
 \int_{\widetilde{M}}
 \bigl(nf\psi-|\nabla_{\tilde{g}}f|\bigr)\,d\tilde{\nu}_g
 \leq 0
\]
for every such $\psi$.
This inequality is linear in $\nu_g$.

Summing $nf\psi-|\nabla_{\tilde{g}}f|$ over each fiber
of $\pi$ gives a function on $M$.
The last inequality says that its integral with respect
to $\nu_g$ is nonpositive.
We are thus led to ask whether, for every finite family
of pairs $(f_i,\psi_i)$, there is a point of $M$ where
the sum of the corresponding functions is nonpositive.

In the next subsection we show that this pointwise estimate
suffices to construct the desired probability measure $\mu$.
To find such a point we will use the maps of nonzero degree
in the definition of iso-enlargeability.

\subsection{A dual formulation}
\label{subsection: dual formulation}

In this subsection we reduce the problem of finding
the probability measure $\mu$ to a pointwise inequality
for finite families of functions.
This reduction does not require iso-enlargeability.

Since we will work with several Riemannian manifolds
in what follows, we first introduce some terminology
and notation in a general setting.
Let $(X,h)$ be a Riemannian manifold of dimension $n$.
We write $C_c^1(X)$ and $C_c(X)$ for the spaces of 
compactly supported $C^1$ functions and compactly supported 
continuous functions on $X$, respectively.
We call a pair $(f,\psi)$ of nonnegative functions on $X$
a \emph{test pair} if
\[
 f\in C_c^1(X),\qquad \psi\in C_c(X),\qquad
 \int_X \psi^n\,dv_h\leq\omega_n.
\]
For a test pair $(f,\psi)$, we set
\[
 L(f,\psi)=nf\psi-|\nabla_h f|.
\]
The normalization of $\psi$ will allow us to compare
the measure $\psi^n\,dv_h$ with Lebesgue measure
on the unit ball in $\mathbb{R}^n$ in the next subsection.

Let $\sigma\colon X\to Y$ be a local isometry between
Riemannian manifolds of the same dimension.
For $u\in C_c(X)$, we define
\[
 (\sigma_*u)(y)=\sum_{x\in\sigma^{-1}(y)}u(x)
 \qquad (y\in Y).
\]
Only finitely many terms are nonzero for each $y\in Y$.
We have $\sigma_*u\in C_c(Y)$. 
Moreover 
$\sigma_*u\in C_c^1(Y)$ if $u\in C_c^1(X)$.
To see this, suppose first that the support of $u$
is contained in an open set $U$ on which $\sigma$
is injective.
Then $\sigma_*u$ is simply the extension by zero
of $u\circ(\sigma|_U)^{-1}$ from $\sigma(U)$ to $Y$.
The general case follows by a partition of unity
subordinate to a cover of $X$ by such open sets.

In particular, for the universal covering
$\pi\colon\widetilde{M}\to M$ and a finite Borel measure
$\lambda$ on $M$, we have
\[
 \int_M \pi_*u\,d\lambda
 =\int_{\widetilde{M}}u\,d\tilde{\lambda}
 \qquad (u\in C_c(\widetilde{M})).
\]
This follows from the definition of the lift
$\tilde{\lambda}$ by the same partition of unity argument.

\begin{lemma}[A dual formulation]
 \label{lemma: dual formulation}
 Let $(M,g)$ be a closed connected Riemannian manifold
 of dimension $n\geq 2$.
 Let $\pi\colon\widetilde{M}\to M$ be the universal covering
 and set $\tilde{g}=\pi^*g$ and $p=n/(n-1)$.
 Then the following two conditions are equivalent.
 \begin{enumerate}
  \item[(i)]
  There exists a Borel probability measure $\mu$ on $M$,
  absolutely continuous with respect to $dv_g$, such that
  \[
   n\omega_n^{1/n}
   \left(\int_{\widetilde{M}} |f|^p\,d\tilde{\mu}\right)^{1/p}
   \leq
   \int_{\widetilde{M}} |\nabla_{\tilde{g}}f|\,
   d\tilde{\nu}_g
  \]
  for every $f\in C_c^1(\widetilde{M})$,
  where
  \[
   d\nu_g=
   \left(\frac{d\mu}{dv_g}\right)^{1/p}dv_g.
  \]

  \item[(ii)]
  For every finite family of test pairs
  $(f_i,\psi_i)$ $(1\leq i\leq m)$ on
  $(\widetilde{M},\tilde{g})$, we have
  \begin{equation}
   \label{eq: pointwise inequality for test pairs}
   \min_{x\in M}
   \sum_{i=1}^m \bigl(\pi_*L(f_i,\psi_i)\bigr)(x)
   \leq 0.
  \end{equation}
 \end{enumerate}
\end{lemma}

Note that Lemma~\ref{lemma: dual formulation}
does not require $M$ to be iso-enlargeable.
We will use iso-enlargeability later
to establish condition (ii).

\begin{proof}
We first prove that (i) implies (ii).
Let $\mu$ be a probability measure as in (i) and set
\[
 \theta_g=\left(\frac{d\mu}{dv_g}\right)^{1/p}.
\]
Then $d\mu=\theta_g^p\,dv_g$ and
$d\nu_g=\theta_g\,dv_g$.

For every test pair $(f,\psi)$ on $\widetilde{M}$,
H\"older's inequality and (i) give
\[
 \begin{aligned}
  n\int_{\widetilde{M}} f\psi\,d\tilde{\nu}_g
  &=n\int_{\widetilde{M}}
  f\psi\,(\theta_g\circ\pi)\,dv_{\tilde{g}}\\
  &\leq n\omega_n^{1/n}
  \left(\int_{\widetilde{M}} f^p\,d\tilde{\mu}\right)^{1/p}\\
  &\leq \int_{\widetilde{M}}
  |\nabla_{\tilde{g}}f|\,d\tilde{\nu}_g.
 \end{aligned}
\]
Hence
\[
 \int_M \pi_*L(f,\psi)\,d\nu_g
 =\int_{\widetilde{M}}L(f,\psi)\,d\tilde{\nu}_g
 \leq 0.
\]
Summing over the given test pairs and using
$\nu_g(M)>0$, we obtain
\eqref{eq: pointwise inequality for test pairs}.
This proves (ii).

Conversely, assume (ii).
We will prove (i) in three steps.

\medskip
\noindent
\textbf{Step 1. Construction of an auxiliary measure.}
Let $\mathcal{C}$ be the collection of all finite sums
\[
 \sum_{i=1}^m \pi_*L(f_i,\psi_i)
\]
over test pairs on $\widetilde{M}$.
Since $L(af,\psi)=aL(f,\psi)$ for $a\geq 0$,
the set $\mathcal{C}$ is a convex cone in the real
Banach space $C(M)$ of continuous functions on $M$.
By (ii), it is disjoint from the open convex cone
\[
 \mathcal{P}=\{v\in C(M)\mid v(x)>0
 \text{ for every }x\in M\}.
\]
By the Hahn--Banach separation theorem
\cite[Theorem~3.4(a)]{Rud91},
there exist a continuous linear functional
$\Lambda\colon C(M)\to\mathbb{R}$ and $c\in\mathbb{R}$
such that
\[
 \Lambda(u)\leq c<\Lambda(v)
 \qquad (u\in\mathcal{C},\ v\in\mathcal{P}).
\]
Since $0\in\mathcal{C}$ and $\mathcal{P}$ contains
all positive constant functions, we have $c=0$.
In particular, $\Lambda(1)>0$.
For $v\geq 0$ in $C(M)$, letting $\varepsilon\downarrow 0$
in $\Lambda(v+\varepsilon)>0$ gives $\Lambda(v)\geq 0$.

By the Riesz representation theorem
\cite[Theorem~1.16]{Mat95},
there exists a nonzero finite positive Borel measure
$\nu$ on $M$ such that
$\Lambda(u)=\int_M u\,d\nu$ for every $u\in C(M)$.
In particular, for every test pair $(f,\psi)$
on $\widetilde{M}$, we have
\begin{equation}
 \label{eq: inequality for the auxiliary measure}
 n\int_{\widetilde{M}} f\psi\,d\tilde{\nu}
 \leq \int_{\widetilde{M}}
 |\nabla_{\tilde{g}}f|\,d\tilde{\nu}.
\end{equation}

\medskip
\noindent
\textbf{Step 2. Absolute continuity of $\nu$.}
Fix a nonnegative function $f\in C_c^1(\widetilde{M})$.
For $u\in C_c(\widetilde{M})$ with $u\neq 0$,
we apply \eqref{eq: inequality for the auxiliary measure}
to the test pair $(f,\psi)$ with
\[
 \psi=\omega_n^{1/n}
 \frac{|u|}{\norm{u}_{L^n(dv_{\tilde{g}})}}.
\]
We obtain
\[
 n\omega_n^{1/n}
 \left|\int_{\widetilde{M}}uf\,d\tilde{\nu}\right|
 \leq \norm{u}_{L^n(dv_{\tilde{g}})}
 \int_{\widetilde{M}}|\nabla_{\tilde{g}}f|\,d\tilde{\nu}.
\]
Since $C_c(\widetilde{M})$ is dense in
$L^n(dv_{\tilde{g}})$,
the linear functional
\[
 u\mapsto\int_{\widetilde{M}}uf\,d\tilde{\nu}
\]
extends to a bounded linear functional on
$L^n(dv_{\tilde{g}})$.
By $L^n$ duality, the measure $f\,d\tilde{\nu}$
has a density $h_f\in L^p(dv_{\tilde{g}})$ satisfying
\begin{equation}
 \label{eq: estimate for the density}
 n\omega_n^{1/n}\norm{h_f}_{L^p(dv_{\tilde{g}})}
 \leq\int_{\widetilde{M}}
 |\nabla_{\tilde{g}}f|\,d\tilde{\nu}.
\end{equation}

For each $x\in M$, choose a lift $\tilde{x} \in \tilde{M}$
and take $f$ to be identically one on a neighborhood
of $\tilde{x}$ on which $\pi$ is injective.
It follows that $\nu$ has an $L^p$ density
on a neighborhood of $x$.
By compactness of $M$, we have
\[
 d\nu=\theta\,dv_g,\qquad
 0\leq\theta\in L^p(M, dv_g).
\]

\medskip
\noindent
\textbf{Step 3. Construction of $\mu$.}
Since \eqref{eq: inequality for the auxiliary measure}
is homogeneous in $\nu$ and $\nu\neq 0$,
we may normalize $\nu$ so that
\[
 \int_M\theta^p\,dv_g=1.
\]
We define a probability measure $\mu$ on $M$ by
\[
 d\mu=\theta^p\,dv_g.
\]
Then
\[
 d\nu_g=
 \left(\frac{d\mu}{dv_g}\right)^{1/p}dv_g
 =\theta\,dv_g=d\nu.
\]

For every nonnegative $f\in C_c^1(\widetilde{M})$,
we have $h_f=f\cdot(\theta\circ\pi)$ almost everywhere.
Hence
\[
 \norm{h_f}_{L^p(dv_{\tilde{g}})}
 =\left(\int_{\widetilde{M}}
 f^p\,d\tilde{\mu}\right)^{1/p}.
\]
It follows from \eqref{eq: estimate for the density} that
\[
 n\omega_n^{1/n}
 \left(\int_{\widetilde{M}} f^p\,d\tilde{\mu}\right)^{1/p}
 \leq\int_{\widetilde{M}}
 |\nabla_{\tilde{g}}f|\,d\tilde{\nu}_g.
\]

For a general $f\in C_c^1(\widetilde{M})$,
apply the above inequality to
\[
 f_\varepsilon=\sqrt{|f|^2+\varepsilon^2}-\varepsilon
 \qquad (\varepsilon>0).
\]
Since $f_\varepsilon\uparrow |f|$ as
$\varepsilon\downarrow 0$ and
$|\nabla_{\tilde{g}}f_\varepsilon|
\leq|\nabla_{\tilde{g}}f|$,
we obtain the desired inequality by applying
the monotone convergence theorem to the left-hand side.
This proves (i).
\end{proof}

We now return to the proof of
Theorem~\ref{theorem: Sobolev inequality on the universal cover}.
By Lemma~\ref{lemma: dual formulation},
it suffices to show that every closed connected
iso-enlargeable Riemannian manifold of dimension $n\geq 2$
satisfies the condition (ii).

In the next subsection we establish a local inequality
for maps of nonzero degree.
We will then apply it to the maps appearing in
the definition of iso-enlargeability.

\subsection{A local inequality for maps of nonzero degree}
\label{subsection: local degree inequality}

We now turn to the geometric part of the proof.
The key to proving \eqref{eq: pointwise inequality for test pairs}
is a local estimate in which the sum of the terms
$nf_i\psi_i-|\nabla_h f_i|$ is bounded above at some point
by $n\norm{dF}$ for a map $F$ of nonzero degree.
In the next subsection, iso-enlargeability will allow us
to make this upper bound arbitrarily small.

Let $\Omega$ be a relatively compact open subset
of an oriented $n$-manifold $N$.
Here \lq\lq{}relatively compact\rq\rq{} 
means that 
the closure $\overline{\Omega}$ is compact.
Let $F$ be a $C^1$ map to $\mathbb{R}^n$
defined on a neighborhood of $\overline{\Omega}$.
For $y\in\mathbb{R}^n\setminus F(\partial\Omega)$,
we denote by $\deg(F,\Omega,y)$
the topological degree of $F$ in $\Omega$ at $y$.
It is locally constant in $y$ on
$\mathbb{R}^n\setminus F(\partial\Omega)$.
For a regular value $y$, we have
\[
 \deg(F,\Omega,y)
 =
 \sum_{x\in F^{-1}(y)\cap\Omega}
 \operatorname{sgn}\left(\det dF_x\right).
\]
Here the determinant is taken in positively oriented bases.
By Sard's theorem, regular values are dense.
Hence, even when $y$ is a critical value,
we can compute $\deg(F,\Omega,y)$
by counting, with signs, the preimages in $\Omega$
of a regular value sufficiently close to $y$.
No regularity assumption on $\partial\Omega$ is needed.

\begin{lemma}
 \label{lemma: local degree inequality}
 Let $(N,h)$ be an oriented Riemannian manifold
 of dimension $n\geq 1$ without boundary, and let
 $\Omega\subset N$ be a relatively compact open set.
 Let $F$ be a $C^1$ map to $\mathbb{R}^n$ defined
 on a neighborhood of $\overline{\Omega}$.
 On the same neighborhood, let $f_i$ be nonnegative
 $C^1$ functions and $\psi_i$ nonnegative continuous
 functions $(1\leq i\leq m)$.
 Suppose that
 \[
  |F(x)|>\sum_{i=1}^m f_i(x)
  \quad (x\in\partial\Omega),
  \qquad
  \deg(F,\Omega,0)\neq 0
 \]
 and that
 \[
  \int_\Omega \psi_i^n\,dv_h\leq\omega_n
  \qquad (1\leq i\leq m).
 \]
 Then there exists $x\in\Omega$ such that
 \begin{equation}
  \label{eq: local degree inequality}
  n\sum_{i=1}^m f_i(x)\psi_i(x)
  \leq n\norm{dF_x}+\sum_{i=1}^m|\nabla_h f_i(x)|.
 \end{equation}
 Here $\norm{dF_x}$ denotes the operator norm of
 $dF_x\colon T_xN\to\mathbb{R}^n$.
\end{lemma}

Note that the assumption implies 
$|F(x)|>0$ for $x\in \partial \Omega$.
So $0\not\in F(\partial \Omega)$ and we can consider the degree 
$\deg(F,\Omega,0)$.

\medskip
\noindent
\textbf{A one-dimensional model.}
Before proving Lemma~\ref{lemma: local degree inequality},
let us illustrate the idea of the proof in the case
where $N=\mathbb{R}$ with the Euclidean metric
and $\Omega=(a,b)$.
Since $\deg(F,\Omega,0)\neq 0$, the values $F(a)$ and $F(b)$
have opposite signs.
Replacing $F$ by $-F$ if necessary, we may assume that
\[
 F(a)<-\sum_{i=1}^m f_i(a),\qquad
 F(b)>\sum_{i=1}^m f_i(b).
\]

To produce the terms $f_i\psi_i$ by differentiation,
we look for functions $T_i$ taking values in $[-1,1]$
such that $T_i'=\psi_i$.
Since $\int_a^b\psi_i(t)\,dt\leq\omega_1=2$,
we can simply set
\[
 T_i(x)=-1+\int_a^x\psi_i(t)\,dt.
\]
Consider the function
\[
 H(x)=F(x)-\sum_{i=1}^m f_i(x)T_i(x).
\]
Since $|T_i|\leq 1$, we have $H(a)<0<H(b)$.
Let $x_0 \in(a,b)$ be the first zero of $H$.
Then $H'(x_0)\geq 0$ since $H(x)<0$ for $a\leq x<x_0$.
At this point, we could prove the desired inequality
simply by expanding $H'(x_0)\geq 0$.
However, in order to motivate the proof in higher
dimensions, we proceed as follows.

We replace each $T_i$ by its value at $x_0$ and set
\[
 z_i=T_i(x_0),\qquad
 G(x)=F(x)-\sum_{i=1}^m f_i(x)z_i.
\]
Then $G(x_0)=0$, and differentiating $G-H$ at $x_0$ gives
\[
 G'(x_0)-H'(x_0)=\sum_{i=1}^m f_i(x_0)\psi_i(x_0).
\]
Hence
\[
 \sum_{i=1}^m f_i(x_0)\psi_i(x_0)
 \leq G'(x_0)
 =F'(x_0)-\sum_{i=1}^m f_i'(x_0)z_i
 \leq |F'(x_0)|+\sum_{i=1}^m|f_i'(x_0)|.
\]
This proves \eqref{eq: local degree inequality} in this case.

How can we choose the $z_i$ in higher dimensions?
Observe that for every interval $I=[u,v]\subseteq[a,b]$,
the length of $T_i(I)$ is
\[
 T_i(v)-T_i(u)=\int_I\psi_i(t)\,dt.
\]
As $I$ shrinks to $x_0$, the intervals $T_i(I)$
shrink to the points $z_i$.
In higher dimensions we use boxes in place of these intervals.
At each stage we compare the $\psi_i^n\,dv_h$-measure
of a common region in $\Omega$ with the volume of the part
of the $i$th box inside the unit ball.
By successively cutting the boxes, we obtain the vectors
$z_i$ as their limits.
At a suitable zero $x_0$ of $G$, the quantity
$|\det dG_{x_0}|^{1/n}$ will play the role of $G'(x_0)$.

\begin{proof}[Proof of Lemma~\ref{lemma: local degree inequality}]
We now return to the general case.
We may assume that $f_i$ and $\psi_i$ are strictly positive
on $\overline{\Omega}$ and that
$\int_\Omega\psi_i^n\,dv_h<\omega_n$ for every $i$.
Indeed, replace each pair $(f_i,\psi_i)$ by
\[
 \left(f_i+\delta,\frac{f_i\psi_i+\varepsilon}{f_i+\delta}\right).
\]
First choose $\delta>0$ small enough to preserve
the boundary inequality.
For this choice of $\delta$, we have
\[
 \int_\Omega
 \left(\frac{f_i\psi_i}{f_i+\delta}\right)^n\,dv_h
 <\omega_n
\]
since $f_i/(f_i+\delta)$ is uniformly less than one
on $\overline{\Omega}$.
The strict inequalities persist for all sufficiently small
$\varepsilon>0$ when we add $\varepsilon$ to the numerator.
This replacement increases each product $f_i\psi_i$
by $\varepsilon$ and leaves $\nabla_h f_i$ unchanged.
Hence it suffices to prove \eqref{eq: local degree inequality}
for the new pairs.

Let $B$ be the closed unit ball in $\mathbb{R}^n$.
For any choice of $z_1,\ldots,z_m\in B$, the map
\[
 G=F-\sum_{i=1}^m f_i z_i
\]
has a zero in $\Omega$.
Indeed, for $x\in\partial\Omega$ we have
\[
 |F(x)-G(x)|\leq\sum_{i=1}^m f_i(x)<|F(x)|.
\]
Hence the straight-line homotopy from $F$ to $G$
avoids zero on $\partial\Omega$, and therefore
\[
 \deg(G,\Omega,0)=\deg(F,\Omega,0)\neq 0.
\]

Our aim is to choose the vectors $z_i$ so that
at some zero $x_0\in\Omega$ of $G$ we have
\begin{equation}
 \label{eq: lower bound for the Jacobian}
 \sum_{i=1}^m f_i(x_0)\psi_i(x_0)\leq J_G(x_0)^{1/n},
 \qquad J_G(x)=|\det dG_x|.
\end{equation}
Here the determinant is computed in orthonormal bases.
As we will see in Step 4, an upper bound for $J_G(x_0)^{1/n}$
will then give \eqref{eq: local degree inequality}.
To choose the $z_i$, we assign a box to each pair
$(f_i,\psi_i)$ and successively cut these boxes.

\medskip
\noindent
\textbf{Step 1. Cutting the boxes.}
At each step we cut all $m$ boxes in the same coordinate
direction and keep one piece of each box.
Let $K_i^\ell$ denote the $i$th box after $\ell$ such steps.
We start with
\[
 K_1^0=\cdots=K_m^0=[-1,1]^n.
\]
All boxes are closed and have sides parallel to the
coordinate axes.
For each $\ell\geq 0$, let
\[
 U_\ell=\left\{x\in\Omega\ \middle|\
 F(x)\in\operatorname{int}
 \left(\sum_{i=1}^m f_i(x)K_i^\ell\right)\right\},
\]
where the sum is the Minkowski sum.
The endpoints of the coordinate intervals of this sum
depend continuously on $x$, so $U_\ell$ is open.
(Thus $U_\ell$ is the open set of points $x\in\Omega$
where we can write $F(x)=\sum_i f_i(x)u_i$
with $u_i\in\operatorname{int}K_i^\ell$.)

We will construct the boxes inductively so that
\begin{equation}
 \label{eq: volume margins}
 e_i^\ell:=|K_i^\ell\cap B|-\int_{U_\ell}\psi_i^n\,dv_h>0
 \qquad (1\leq i\leq m).
\end{equation}
Here $|\cdot|$ denotes Lebesgue measure in $\mathbb{R}^n$.
For $\ell=0$, this follows from $U_0\subseteq\Omega$,
$|K_i^0\cap B|=\omega_n$ and the strict integral
inequalities established at the beginning of the proof.
Note that \eqref{eq: volume margins} ensures that each
$K_i^\ell$ has nonempty interior.

Suppose that $K_1^\ell,\ldots,K_m^\ell$ have been
constructed and satisfy \eqref{eq: volume margins}.
We now construct $K_1^{\ell+1},\ldots,K_m^{\ell+1}$.
We cut the boxes successively in the coordinate directions
\[
 1,2,\ldots,n,\quad 1,2,\ldots,n,\quad\ldots.
\]
More precisely, write
\[
 \ell=rn+(k-1),\qquad r\geq 0,\quad 1\leq k\leq n,
\]
where $r$ and $k$ are integers.
At this step we cut each box by a hyperplane
perpendicular to the $k$th coordinate axis.
Let $[\alpha_i,\beta_i]$ be the projection of $K_i^\ell$
onto this axis.

For $t=(t_1,\ldots,t_m)\in\prod_i[\alpha_i,\beta_i]$,
consider cutting each $K_i^\ell$ along the hyperplane
$y_k=t_i$.
We call
\[
 K_i^\ell\cap\{y_k\leq t_i\}
 \quad\text{and}\quad
 K_i^\ell\cap\{y_k\geq t_i\}
\]
the lower and upper pieces of $K_i^\ell$, respectively.

Put
\[
 \begin{aligned}
  A_i(t_i)&=|K_i^\ell\cap B\cap\{y_k\leq t_i\}|,\\
  U_\ell^-(t)&=\left\{x\in U_\ell\ \middle|\
  F_k(x)<\sum_{j=1}^m f_j(x)t_j\right\}.
 \end{aligned}
\]
Here $F_k$ is the $k$th component of $F$.
If we replace each $K_i^\ell$ by its lower piece
in the definition of $U_\ell$,
then the resulting open set is precisely $U_\ell^-(t)$.
Indeed, the upper endpoint of the $k$th coordinate interval
of $\sum_i f_i(x)K_i^\ell$ becomes $\sum_i f_i(x)t_i$,
and all the other endpoints remain unchanged.

We claim that we can choose $t$ so that
\begin{equation}
 \label{eq: simultaneous cuts}
 A_i(t_i)=\int_{U_\ell^-(t)}\psi_i^n\,dv_h
 +\frac{e_i^\ell}{2}
 \qquad (1\leq i\leq m).
\end{equation}
The integral on the right may be discontinuous in $t$,
but it is nondecreasing in each coordinate.
Call $t$ admissible if
\[
 A_i(t_i)\leq\int_{U_\ell^-(t)}\psi_i^n\,dv_h
 +\frac{e_i^\ell}{2}
 \qquad (1\leq i\leq m).
\]
Since $A_i(\alpha_i)=0$ for every $i$,
the tuple $(\alpha_1,\ldots,\alpha_m)$ is admissible.
Let $t^*$ be the coordinatewise supremum of 
all admissible tuples.
For each $i$, take a sequence of admissible tuples
whose $i$th coordinates tend to $t_i^*$.
Since $A_i$ is continuous and
$U_\ell^-(t)\subseteq U_\ell^-(t^*)$ for 
every admissible $t$,
we see that $t^*$ is admissible.

If the $i$th inequality were strict at $t^*$, then
$t_i^*<\beta_i$ since $A_i(\beta_i)=|K_i^\ell\cap B|$
exceeds the right-hand side
by the induction hypothesis.
By continuity of $A_i$ we could increase $t_i^*$ slightly
while preserving all the inequalities, 
since this can only
enlarge $U_\ell^-(t)$.
This contradicts the definition of $t^*$ 
and proves the claim.

We now cut each $K_i^\ell$ along the hyperplane
$y_k=t_i^*$ and denote its lower and upper pieces by
\[
 K_i^{\ell,-}=K_i^\ell\cap\{y_k\leq t_i^*\},\qquad
 K_i^{\ell,+}=K_i^\ell\cap\{y_k\geq t_i^*\},
\]
respectively.
In the definition of $U_\ell$, replacing each $K_i^\ell$
by its lower piece $K_i^{\ell,-}$ gives $U_\ell^-(t^*)$,
while replacing each $K_i^\ell$ by its upper piece
$K_i^{\ell,+}$ gives
\[
 U_\ell^+(t^*)=\left\{x\in U_\ell\ \middle|\
 F_k(x)>\sum_{j=1}^m f_j(x)t_j^*\right\}.
\]
By \eqref{eq: simultaneous cuts},
\[
 |K_i^{\ell,-}\cap B|-\int_{U_\ell^-(t^*)}\psi_i^n\,dv_h
 =\frac{e_i^\ell}{2}.
\]
Since the cutting hyperplanes have zero Lebesgue measure
and $U_\ell^-(t^*)$ and $U_\ell^+(t^*)$ are disjoint,
subtraction gives
\[
 |K_i^{\ell,+}\cap B|-\int_{U_\ell^+(t^*)}\psi_i^n\,dv_h
 \geq\frac{e_i^\ell}{2}.
\]

Let $w_k(K)$ denote the width of a box $K$
in the $k$th direction.
Since the widths of the two pieces add up to the original
width, we can choose a single sign $\eta\in\{-,+\}$ 
such that
\[
 \sum_{i=1}^m w_k(K_i^{\ell,\eta})
 \leq\frac{1}{2}\sum_{i=1}^m w_k(K_i^\ell).
\]
We set
\[
 K_i^{\ell+1}=K_i^{\ell,\eta}
 \qquad (1\leq i\leq m).
\]
Since we have chosen the same sign $\eta$ for all $i$,
we have $U_{\ell+1}=U_\ell^\eta(t^*)$.
Hence, by the above estimates 
for the lower and upper pieces,
we have, for every $i$,
\[
 \begin{aligned}
  e_i^{\ell+1}
  &=|K_i^{\ell+1}\cap B|
    -\int_{U_{\ell+1}}\psi_i^n\,dv_h\\
  &=|K_i^{\ell,\eta}\cap B|
    -\int_{U_\ell^\eta(t^*)}\psi_i^n\,dv_h\\
  &\geq\frac{e_i^\ell}{2}>0.
 \end{aligned}
\]
This completes the induction.

After each round of $n$ cuts, the sum of the widths
in each coordinate direction is at most half
its previous value.
Hence, for each $i$, the nested boxes
$K_i^0\supseteq K_i^1\supseteq K_i^2\supseteq\cdots$
shrink to a point $z_i$.
Since every $K_i^\ell$ meets the closed ball $B$
by \eqref{eq: volume margins}, we have $z_i\in B$.
We now set $G=F-\sum_i f_i z_i$.

\medskip
\noindent
\textbf{Step 2. Comparing volumes.}
Let $W\subseteq\Omega$ be any open set such that
$0\in\operatorname{int}G(W)$.
(Note that we can take $W=\Omega$.
Indeed, since $\deg(G,\Omega,0)\neq 0$,
the local constancy of the degree gives
$\deg(G,\Omega,y)\neq 0$ for all $y$ sufficiently
close to zero.
Hence $G(\Omega)$ contains a neighborhood of zero.)

Set
\[
 s_i=\inf_W f_i,\qquad r_i=\inf_W\psi_i,\qquad
 D_\ell=\sum_{i=1}^m s_i(K_i^\ell-z_i),\qquad
 V_\ell=W\cap U_\ell.
\]
Here $K_i^\ell-z_i$ denotes the translate of $K_i^\ell$
by $-z_i$.
As $D_\ell$ shrinks to $\{0\}$,
we have $D_\ell\subset G(W)$ 
for all sufficiently large $\ell$.
Fix such an $\ell$.

We claim that
\[
 \operatorname{int}D_\ell\subset G(V_\ell).
\]
Indeed, take $y\in\operatorname{int}D_\ell$
and choose $x\in W$ with $G(x)=y$.
Since $z_i\in K_i^\ell$, the convex set
$K_i^\ell-z_i$ contains zero.
Hence, by $0\leq s_i\leq f_i(x)$, we have
\[
 s_i(K_i^\ell-z_i)
 \subseteq f_i(x)(K_i^\ell-z_i)
 \qquad (1\leq i\leq m).
\]
Taking Minkowski sums, we obtain
\[
 D_\ell\subseteq\sum_{i=1}^m f_i(x)(K_i^\ell-z_i).
\]

Since $y\in\operatorname{int}D_\ell$, we have
\[
 G(x)=y\in\operatorname{int}
 \left(\sum_{i=1}^m f_i(x)(K_i^\ell-z_i)\right).
\]
Adding $\sum_i f_i(x)z_i$ to both sides, we obtain
\[
 F(x)=y+\sum_{i=1}^m f_i(x)z_i
 \in\operatorname{int}
 \left(\sum_{i=1}^m f_i(x)K_i^\ell\right).
\]
Thus $x\in U_\ell$ and hence $y\in G(V_\ell)$.

Write $v_\ell=\vol_h(V_\ell)$.
Since each $K_i^\ell$ has positive volume and $s_i>0$,
the box $D_\ell$ has nonempty interior.
In particular, $V_\ell$ is a nonempty open set and $v_\ell>0$.
We have
\[
 v_\ell^{1/n}\sum_i s_i r_i
 \leq\sum_i s_i|K_i^\ell|^{1/n}
 \leq |D_\ell|^{1/n}
 \leq v_\ell^{1/n}\sup_{V_\ell}J_G^{1/n}.
\]
The first inequality follows from
\eqref{eq: volume margins}, since
\[
 v_\ell r_i^n\leq\int_{V_\ell}\psi_i^n\,dv_h
 \leq\int_{U_\ell}\psi_i^n\,dv_h
 \leq |K_i^\ell\cap B|\leq |K_i^\ell|.
\]

The second inequality is a special case of
the Brunn--Minkowski inequality.
Since all the boxes have sides parallel to the
coordinate axes, we can give an elementary proof
using H\"older's inequality.
Let $d_{ik}$ be the width of $K_i^\ell$
in the $k$th direction.
For $n\geq 2$, applying H\"older's inequality
with all $n$ exponents equal to $n$, 
we obtain\footnote{
We apply the following inequality with
$a_{ik}=(s_i d_{ik})^{1/n}$.
\[
 \sum_{i=1}^m\prod_{k=1}^n a_{ik}
 \leq
 \prod_{k=1}^n
 \left(\sum_{i=1}^m a_{ik}^n\right)^{1/n}
 \qquad (a_{ik}\geq 0).
\]
}
\[
 \begin{aligned}
 \sum_i s_i\left(\prod_{k=1}^n d_{ik}\right)^{1/n}
 &=\sum_i\prod_{k=1}^n(s_i d_{ik})^{1/n}\\
 &\leq\prod_{k=1}^n
 \left(\sum_i s_i d_{ik}\right)^{1/n}\\
 &=|D_\ell|^{1/n}.
 \end{aligned}
\]
For $n=1$, the inequality is trivially an equality.

Finally, since $|\partial D_\ell|=0$, the inclusion
$\operatorname{int}D_\ell\subseteq G(V_\ell)$
and the area formula give\footnote{
The area formula counts the volume of the image with
multiplicity, so $G$ need not be injective on $V_\ell$.
}
\[
 |D_\ell|=|\operatorname{int}D_\ell|
 \leq |G(V_\ell)|\leq \int_{V_\ell}J_G\,dv_h
 \leq v_\ell\sup_{V_\ell}J_G.
\]
Canceling $v_\ell^{1/n}$, we obtain
\begin{equation}
 \label{eq: local volume comparison for boxes}
 \sum_{i=1}^m (\inf_W f_i)(\inf_W\psi_i)
 \leq\sup_{W\cap U_\ell}J_G^{1/n}
\end{equation}
for all sufficiently large $\ell$.

\medskip
\noindent
\textbf{Step 3. Finding a regular zero.}
We apply \eqref{eq: local volume comparison for boxes} twice.
First take $W=\Omega$.
Since the $f_i$ and $\psi_i$ are strictly positive
on the compact set $\overline{\Omega}$, the left-hand side
of \eqref{eq: local volume comparison for boxes}
is bounded below by a positive constant independent of $\ell$.
We can therefore choose $x_\ell\in U_\ell$ with
$J_G(x_\ell)$ bounded away from zero.

By the definition of $U_\ell$,
\[
 G(x_\ell)\in\sum_{i=1}^m f_i(x_\ell)(K_i^\ell-z_i).
\]
Since the $f_i$ are bounded and the boxes shrink to the $z_i$,
we have $G(x_\ell)\to 0$.
Passing to a subsequence, we may assume that
$x_\ell\to x_0\in\overline{\Omega}$.
By continuity, $G(x_0)=0$ and $J_G(x_0)>0$.
Since $G$ has no zero on $\partial\Omega$,
we have $x_0\in\Omega$.

By the inverse function theorem, $G(W)$ contains
a neighborhood of zero for every open neighborhood
$W\subseteq\Omega$ of $x_0$.
Applying \eqref{eq: local volume comparison for boxes}
again, we obtain
\[
 \sum_{i=1}^m(\inf_W f_i)(\inf_W\psi_i)
 \leq\sup_W J_G^{1/n}.
\]
Letting $W$ shrink to $x_0$ gives
\eqref{eq: lower bound for the Jacobian} by continuity.

\medskip
\noindent
\textbf{Step 4. Estimating the Jacobian from above.}
Let $dG_{x_0}=QP$ be the polar decomposition, where
$Q\colon T_{x_0}N\to\mathbb{R}^n$ is a linear isometry
and $P$ is positive definite.
Since $Q$ is an isometry, $J_G(x_0)=\det P$.
Applying the arithmetic-geometric mean inequality
to the eigenvalues of $P$ and using
$dG_{x_0}=dF_{x_0}-\sum_i z_i\otimes (df_i)_{x_0}$, 
we obtain
\[
 \begin{aligned}
  nJ_G(x_0)^{1/n}
  &\leq\operatorname{tr}P
  =\operatorname{tr}(Q^*dG_{x_0})\\
  &=\operatorname{tr}(Q^*dF_{x_0})
    -\sum_{i=1}^m\langle Q^*z_i,\nabla_h f_i(x_0)\rangle_h\\
  &\leq n\norm{dF_{x_0}}+\sum_{i=1}^m|\nabla_h f_i(x_0)|.
 \end{aligned}
\]
To see the last inequality, take an orthonormal basis
$e_1,\ldots,e_n$ of $T_{x_0}N$.
Since $Q$ is a linear isometry, we have
\[
 \operatorname{tr}(Q^*dF_{x_0})
 =\sum_{j=1}^n\langle dF_{x_0}e_j,Qe_j\rangle
 \leq\sum_{j=1}^n|dF_{x_0}e_j|
 \leq n\norm{dF_{x_0}}.
\]
We also have $|Q^*z_i|=|z_i|\leq 1$.

Combining this with \eqref{eq: lower bound for the Jacobian}
gives \eqref{eq: local degree inequality} at the point $x_0$.
\end{proof}

\subsection{Proof of Theorem~\ref{theorem: Sobolev inequality on the universal cover}}
\label{subsection: proof of Sobolev inequality on the universal cover}

Here we prove 
Theorem~\ref{theorem: Sobolev inequality on the universal cover}.
Let us recall the setting and our goal.
Let $(M,g)$ be a closed connected iso-enlargeable
Riemannian manifold of dimension $n\geq 2$.
Let $\pi\colon\widetilde{M}\to M$ be the universal covering
and set $\tilde{g}=\pi^*g$.

Our goal is to find a \emph{single} Borel probability
measure $\mu$ on $M$, absolutely continuous with respect
to $dv_g$, such that the Sobolev inequality
\eqref{eq: Sobolev inequality on the universal cover revisited}
holds for \emph{every} $f\in C_c^1(\widetilde{M})$.

By Lemma~\ref{lemma: dual formulation}, it suffices to prove
\eqref{eq: pointwise inequality for test pairs}.
Let $(f_i,\psi_i)$ $(1\leq i\leq m)$ be a finite family
of test pairs on $(\widetilde{M},\tilde{g})$.
Since $M$ is compact and $L(cf_i,\psi_i)=cL(f_i,\psi_i)$
for $c>0$, we may multiply all the $f_i$ by the same
positive constant and assume that
\begin{equation}
 \label{eq: normalization of the test pairs}
 \sum_{i=1}^m\pi_*f_i<1\qquad\text{on }M.
\end{equation}

Set
\[
 A=\sum_{i=1}^m\pi_*L(f_i,\psi_i)\in C(M).
\]
We will show that
\begin{equation}
 \label{eq: approximate pointwise inequality}
 \min_{x\in M}A(x)\leq n\varepsilon
\end{equation}
for every sufficiently small $\varepsilon>0$.

\medskip
\noindent
\textbf{The case of the torus.}
Before proceeding to the general case, let us first prove
\eqref{eq: pointwise inequality for test pairs}
in the case of the torus
$M=\mathbb{T}^n=\mathbb{R}^n/\mathbb{Z}^n$.
The proof in this case is substantially simpler
than in the general case.
We do not assume that the metric $g$ is flat.
In this case, the universal cover is
$\widetilde{M}=\mathbb{R}^n$, and the metric
$\tilde{g}$ is $\mathbb{Z}^n$-periodic.

For $R>0$, set
\[
 \Omega_R=\{x\in\mathbb{R}^n\mid |x|<R\},
 \qquad
 F_R(x)=\frac{x}{R}.
\]
Here $|\cdot|$ denotes the Euclidean norm.
We have
\[
 |F_R|=1\quad\text{on }\partial\Omega_R,\qquad
 \deg(F_R,\Omega_R,0)=1.
\]
Moreover, by the periodicity of $\tilde{g}$, there exists
a positive constant $C$ independent of $R$ such that
\[
 \norm{d(F_R)_x}\leq\frac{C}{R}
 \qquad (x\in\mathbb{R}^n).
\]
Here the operator norm is computed with respect to
$\tilde{g}$ on the domain and the Euclidean metric
on the target.

For each $k\in\mathbb{Z}^n$, consider the translates
\[
 f_{i,k}(x)=f_i(x+k),\qquad
 \psi_{i,k}(x)=\psi_i(x+k).
\]
Since all the $f_i$ and $\psi_i$ have compact support,
we can choose a finite nonempty set
$\Lambda_R\subset\mathbb{Z}^n$ such that
$f_{i,k}$ and $\psi_{i,k}$ vanish on a neighborhood
of $\overline{\Omega_R}$ for every $i$ and every
$k\notin\Lambda_R$.

Since translations by integer vectors are isometries
of $(\mathbb{R}^n,\tilde{g})$, we have
\[
 \int_{\Omega_R}\psi_{i,k}^n\,dv_{\tilde{g}}
 \leq\int_{\mathbb{R}^n}\psi_i^n\,dv_{\tilde{g}}
 \leq\omega_n.
\]

In what follows, we write $\sum_{i,k}$ for the sum over
$1\leq i\leq m$ and $k\in\Lambda_R$.
By \eqref{eq: normalization of the test pairs},
for $x\in\partial\Omega_R$ we have
\[
 \sum_{i,k}f_{i,k}(x)
 =\sum_{i=1}^m(\pi_*f_i)(\pi(x))
 <1=|F_R(x)|.
\]
Moreover, since translations by integer vectors
preserve the metric $\tilde{g}$, we have
\[
 L(f_{i,k},\psi_{i,k})(x)=L(f_i,\psi_i)(x+k).
\]
Hence, for every $x\in\Omega_R$,
\[
 \sum_{i,k}L(f_{i,k},\psi_{i,k})(x)
 =\sum_{i=1}^m\bigl(\pi_*L(f_i,\psi_i)\bigr)(\pi(x))
 =A(\pi(x)).
\]

Applying Lemma~\ref{lemma: local degree inequality}
to $F_R$ and the functions $f_{i,k}$ and $\psi_{i,k}$
on $(\mathbb{R}^n,\tilde{g})$,
we obtain a point $x_R\in\Omega_R$ such that
\[
 \begin{aligned}
  A(\pi(x_R))
  &=\sum_{i,k}L(f_{i,k},\psi_{i,k})(x_R)\\
  &\leq n\norm{d(F_R)_{x_R}}
  \leq\frac{nC}{R}.
 \end{aligned}
\]
Letting $R\to\infty$, we obtain
\[
 \min_{x\in M}A(x)\leq 0.
\]
This proves \eqref{eq: pointwise inequality for test pairs}
in the case of the torus.
By Lemma~\ref{lemma: dual formulation} and the conformal
invariance of
\eqref{eq: Sobolev inequality on the universal cover revisited},
this completes the proof of
Theorem~\ref{theorem: Sobolev inequality on the universal cover}
for $M=\mathbb{T}^n$.

\medskip
\noindent
\textbf{The general case.}
We now return to the case of a general iso-enlargeable
manifold $(M,g)$.
Our strategy is to carry out the above argument
on the manifold $N$ appearing in the definition
of iso-enlargeability.

The role of the map $F_R$ will be played by a map
$F\colon N\to\mathbb{R}^n$ obtained from the
$\varepsilon$-Lipschitz map $\Phi\colon N\to S^n$
of nonzero degree.

The main difficulty is to find a substitute for
the translations by integer vectors.
To this end, observe that in the case of the torus,
each translation
\[
 \sigma_k\colon\mathbb{R}^n\to\mathbb{R}^n,
 \qquad x\mapsto x+k,\qquad k\in\mathbb{Z}^n,
\]
is a lift of $\pi$ through $\pi$ itself, i.e.,
\[
 \pi\circ\sigma_k=\pi.
\]
This suggests that in the general case we should look
for lifts of $\pi\colon\widetilde{M}\to M$
through the local isometry $\rho\colon N\to M$.

If $\rho$ were a covering map, such lifts would exist
by the simple connectivity of $\widetilde{M}$.
In general, however, $\rho$ need not be a covering map.
We will overcome this difficulty by constructing lifts
of $\pi$ on a neighborhood of the supports of
the test functions.
For this purpose, we will again make use of
the $\varepsilon$-Lipschitz map $\Phi$.

\medskip
\noindent
\textbf{Step 1. Choosing paths on the universal cover.}
Let
\[
 K=\bigcup_{i=1}^m
 \bigl(\operatorname{supp}f_i\cup\operatorname{supp}\psi_i
 \bigr)
 \subset\widetilde{M}.
\]
We may assume that $\pi(K)=M$, since otherwise $A$ vanishes
at every point of $M\setminus\pi(K)$.

Fix a base point $x_*\in\widetilde{M}$.
Cover $K$ by finitely many strongly convex\footnote{
Here an open ball $B$ is said to be \emph{strongly convex}
if any two points of $B$ are joined by a unique
minimizing geodesic in $\widetilde{M}$
and this geodesic is entirely contained in $B$.
Sufficiently small open balls are strongly
convex (see \cite[Chapter IV, Theorem 5.3]{Sak96}).
}
open balls
$B_1,\ldots,B_r$ in $\widetilde{M}$ and set
$W=\bigcup_{a=1}^r B_a$.
For each $a$, choose a piecewise smooth path from $x_*$
to the center of $B_a$.
For $x\in B_a$, let $\gamma_{a,x}$ be the path obtained
by following this path and then the minimizing geodesic
from the center to $x$.
Thus $\gamma_{a,x}$ depends continuously on $x\in B_a$.

A point in the intersection of two balls comes with
two paths from $x_*$.
To make the lifts constructed below agree on the overlap,
we proceed as follows.
For each pair $a<b$ with $B_a\cap B_b\neq\varnothing$,
choose one point $x_{ab}\in B_a\cap B_b$.
Since $\widetilde{M}$ is simply connected, we can choose
a piecewise smooth homotopy from $\gamma_{a,x_{ab}}$
to $\gamma_{b,x_{ab}}$ keeping both endpoints fixed.

Take $R>0$ large enough to bound the lengths of all
the paths $\gamma_{a,x}$ and of all the intermediate paths
in these homotopies.
Such an $R$ exists since the balls have bounded radii
and we have chosen only finitely many piecewise smooth
homotopies.
(In particular, we can fix $R$ before choosing
$\varepsilon$.)

\medskip
\noindent
\textbf{Step 2. A map of nonzero degree.}
Let $\varepsilon>0$ satisfy $R\varepsilon<1/4$.
By Definition~\ref{definition: iso-enlargeability},
there exist a connected oriented Riemannian $n$-manifold
$(N,h)$ without boundary, a local isometry $\rho\colon N\to M$
and a smooth $\varepsilon$-Lipschitz map
$\Phi\colon N\to S^n$ of nonzero degree
which is constant outside a compact subset of $N$.
After a rotation of $S^n$, we may assume that this constant
is the south pole $(0,-1)\in\mathbb{R}^n\times\mathbb{R}$.
Write
\[
 \Phi=(F,s)\colon N\to S^n\subset\mathbb{R}^n\times\mathbb{R}
\]
and set
\[
 \Omega=\{y\in N\mid s(y)>0\}.
\]
Then $\Omega$ is relatively compact in $N$ and
\begin{equation}
 \label{eq: northern hemisphere}
 |F|=1\quad\text{on }\partial\Omega,\qquad
 \deg(F,\Omega,0)=\pm\deg\Phi\neq 0,\qquad
 \norm{dF}\leq\varepsilon.
\end{equation}
Indeed, $|F|^2+s^2=1$ and $s=0$ on $\partial\Omega$.
The projection onto the first $n$ coordinates maps the open
northern hemisphere diffeomorphically onto the open unit ball.
Thus, for a regular value $v$ of $F|_\Omega$ close to zero,
counting its preimages in $\Omega$ amounts to counting
the preimages of $(v,\sqrt{1-|v|^2})$ under $\Phi$,
up to an overall sign.
Finally, the projection is $1$-Lipschitz.

\medskip
\noindent
\textbf{Step 3. Lifting paths to $N$.}
Since $\rho$ is a local isometry, we can always
lift a path in $M$ locally to $N$, provided that
a lift of its initial point is given.
However, since $N$ need not be complete,
a local lift may fail to extend 
to the whole path.\footnote{
For example, consider the inclusion
$\rho\colon(0,1)\hookrightarrow\mathbb{R}$
and the path $\gamma(t)=1/2+t$ $(0\leq t\leq 1)$
in $\mathbb{R}$.
The lift starting at $1/2$ is given by
$\tilde{\gamma}(t)=1/2+t$ for $0\leq t<1/2$.
As $t\uparrow 1/2$, the lift approaches the missing
endpoint $1$ of the interval $(0,1)$ and hence
cannot be extended to $t=1/2$.
}
We will use the last coordinate $s$ of $\Phi$
to rule out this possibility by showing that
the lifts stay in a compact subset of $N$.

More precisely, let $z\in N$ be any point satisfying
$s(z)\geq-1/2$.
We claim that every piecewise smooth path
$\gamma\colon[0,1]\to M$ of length at most $R$
with $\gamma(0)=\rho(z)$ admits a unique lift to $N$
starting at $z$.

Uniqueness follows from the local injectivity of $\rho$.
Indeed, the set of times at which two such lifts agree
is both open and closed in $[0,1]$ and contains $0$.

To prove existence, note that any partial lift of $\gamma$
preserves length since $\rho$ is a local isometry.
Since $s$ is $\varepsilon$-Lipschitz, every point $y$
of a partial lift starting at $z$ satisfies
\[
 s(y)\geq s(z)-\varepsilon R>-3/4.
\]
The set $\{s\geq-3/4\}$ is compact since $s=-1$
outside a compact set.
If a lift is defined on $[0,t_0)$, it satisfies the Cauchy
criterion as $t\uparrow t_0$, 
since the length of the original
path on $[t,t_0]$ tends to zero.
By compactness the lift has a limit in $N$ at $t_0$.
A local inverse of $\rho$ at this limit extends the lift.
This proves the claim without 
any completeness assumption on $N$.

Set
\[
 Z=\{z\in\rho^{-1}(\pi(x_*))\mid s(z)\geq-1/2\}.
\]
This is a finite set since the fiber of $\rho$ is closed
and discrete and $\{s\geq-1/2\}$ is compact.
We will see in Step 4 that $Z$ is nonempty.

Fix $z\in Z$.
For $x\in B_a$, let $\sigma_{z,a}(x)\in N$ be the endpoint
of the lift of $\pi\circ\gamma_{a,x}$ starting at $z$.
In particular,
\[
 \sigma_{z,a}(x)\in\rho^{-1}(\pi(x)).
\]
These endpoints depend continuously on $x$.
Indeed, along any given lift we can subdivide the parameter
interval into finitely many subintervals on each of which
the lift is given by a local inverse of $\rho$.
The same local inverses work for all 
sufficiently nearby paths
with the same initial point.

Since $\sigma_{z,a}\colon B_a\to N$ is continuous and
$\rho\circ\sigma_{z,a}=\pi|_{B_a}$,
it is locally given by the composition of $\pi$
with a local inverse of $\rho$.
Since both $\pi$ and $\rho$ are local isometries,
it follows that
\[
 \sigma_{z,a}\colon (B_a,\tilde{g})\to(N,h)
\]
is a local isometry.

For each nonempty overlap $B_a\cap B_b$, 
project the homotopy
chosen in Step 1 by $\pi$ and lift each intermediate path
starting at $z$.
The endpoints vary continuously by the same argument
and lie in the discrete fiber $\rho^{-1}(\pi(x_{ab}))$.
Hence $\sigma_{z,a}(x_{ab})=\sigma_{z,b}(x_{ab})$.
Since the intersection of two strongly convex balls
is connected, uniqueness of lifts gives
$\sigma_{z,a}=\sigma_{z,b}$ on $B_a\cap B_b$.
We thus obtain a local isometry
\[
 \sigma_z\colon (W,\tilde{g})\to(N,h)
\]
satisfying $\rho\circ\sigma_z=\pi|_W$.

\medskip
\noindent
\textbf{Step 4. Counting the lifts.}
We claim that for every $u\in C_c(\widetilde{M})$
supported in $K$,
\begin{equation}
 \label{eq: sum over local lifts}
 \sum_{z\in Z}(\sigma_z)_*u=(\pi_*u)\circ\rho
 \qquad\text{on }\overline{\Omega}.
\end{equation}
Here we regard $u$ 
as a function on $W$ on the left-hand side.

Fix $y\in\overline{\Omega}$.
Since $\pi(K)=M$, there exists at least one
$x\in K$ with $\pi(x)=\rho(y)$.
For each such $x$,
we show that there is exactly one $z\in Z$
such that $\sigma_z(x)=y$.
Choose $a$ with $x\in B_a$ and lift the path
$\pi\circ\gamma_{a,x}$ backwards from $y$.
This is possible by Step 3 since $s(y)\geq 0$.
The endpoint $z$ of this reverse lift satisfies
\[
 \rho(z)=\pi(x_*),\qquad s(z)\geq-\varepsilon R>-1/4.
\]
In particular, $z\in Z$.
Reversing the lift gives $\sigma_z(x)=y$,
and uniqueness of the reverse lift gives uniqueness of $z$.
Conversely, $\sigma_z(x)=y$ implies $\pi(x)=\rho(y)$.

Thus the two sides of \eqref{eq: sum over local lifts}
both count $u(x)$ exactly once for each $x\in K$
with $\pi(x)=\rho(y)$.
This proves the claim.
It also shows that $Z$ is nonempty, since $\Omega$ is
nonempty and $\pi(K)=M$.

\medskip
\noindent
\textbf{Step 5. Transferring the test pairs.}
We regard each $(f_i,\psi_i)$ as a test pair on $W$.
For $1\leq i\leq m$ and $z\in Z$, set\footnote{
In the case of the torus, we have
$((\sigma_{-k})_*u)(x)=u(x+k)$.
Thus the following definitions recover the translates
$f_{i,k}$ and $\psi_{i,k}$ introduced above
when we replace $\sigma_z$ by $\sigma_{-k}$.
}
\[
 f_{i,z}=(\sigma_z)_*f_i,\qquad
 \psi_{i,z}=\bigl((\sigma_z)_*(\psi_i^n)\bigr)^{1/n}.
\]
By the definition of the pushforward under a local isometry
in \S~\ref{subsection: dual formulation},
we have $f_{i,z}\in C_c^1(N)$ and $\psi_{i,z}\in C_c(N)$.
Since $\sigma_z$ is a local isometry, the change of variables
formula on its local inverse branches gives
\[
 \int_N\psi_{i,z}^n\,dv_h
 =\int_W\psi_i^n\,dv_{\tilde{g}}\leq\omega_n.
\]
Hence $(f_{i,z},\psi_{i,z})$ is a test pair on $(N,h)$.

The map $\sigma_z$ need not be injective.
Nevertheless, we have
\begin{equation}
 \label{eq: pushing forward a test pair}
 L(f_{i,z},\psi_{i,z})\geq(\sigma_z)_*L(f_i,\psi_i).
\end{equation}
Indeed, for each $y\in N$ 
we have $\psi_{i,z}(y)\geq\psi_i(x)$
for every $x\in\sigma_z^{-1}(y)$.
Multiplying by $f_i(x)$ and summing over this fiber gives
\[
 f_{i,z}\psi_{i,z}\geq(\sigma_z)_*(f_i\psi_i).
\]
On the other hand, 
differentiating the sum defining $f_{i,z}$
along the local inverse branches and using the triangle
inequality, we obtain
\[
 |\nabla_h f_{i,z}|
 \leq(\sigma_z)_*|\nabla_{\tilde{g}}f_i|.
\]
These two inequalities give 
\eqref{eq: pushing forward a test pair}.

\medskip
\noindent
\textbf{Step 6. Applying the local degree inequality.}
We write $\sum_{i,z}$ for the sum over $1\leq i\leq m$
and $z\in Z$.
By \eqref{eq: sum over local lifts} and
\eqref{eq: normalization of the test pairs}, we have
\[
 \sum_{i,z} f_{i,z}
 =\left(\sum_{i=1}^m\pi_*f_i\right)\circ\rho
 <1=|F|\qquad\text{on }\partial\Omega.
\]
By Step 5, each $\psi_{i,z}$ satisfies
\[
 \int_\Omega \psi_{i,z}^n\,dv_h
 \leq\int_N \psi_{i,z}^n\,dv_h\leq\omega_n.
\]

Moreover, by \eqref{eq: pushing forward a test pair}
and \eqref{eq: sum over local lifts},
\[
 \sum_{i,z} L(f_{i,z},\psi_{i,z})
 \geq\sum_{i,z}(\sigma_z)_*L(f_i,\psi_i)
 =A\circ\rho\qquad\text{on }\Omega.
\]
Here we used the fact that each $L(f_i,\psi_i)$
is supported in $K$.

By Lemma~\ref{lemma: local degree inequality}
and \eqref{eq: northern hemisphere}, there exists
$y\in\Omega$ such that
\[
 A(\rho(y))
 \leq\sum_{i,z}L(f_{i,z},\psi_{i,z})(y)
 \leq n\norm{dF_y}\leq n\varepsilon.
\]
This proves \eqref{eq: approximate pointwise inequality}.

Since $A$ is independent of $\varepsilon$, we can let
$\varepsilon\downarrow 0$ to obtain
\eqref{eq: pointwise inequality for test pairs}.
Lemma~\ref{lemma: dual formulation} now gives the desired
probability measure $\mu$.
As observed at the beginning of this section, the same
$\mu$ works for every metric in the conformal class of $g$.
This completes the proof of
Theorem~\ref{theorem: Sobolev inequality on the universal cover}.
\qed

\subsection*{AI disclosure and acknowledgments}

The present work grew out of our earlier study of 
waist inequalities in \cite{HuoOuyangShiTsukamoto}.
The authors have been studying Urysohn width,
a subject closely related to systolic geometry,
with the help of ChatGPT
(GPT-5.6 Sol, GPT-6 Astra, and GPT-6.2 Astra).
In the course of this study, we came across
a striking example closely related to
the sharp systolic inequality.
Inspired by this example, we decided to tackle
the volume comparison conjecture of
Gromov and Guth.

ChatGPT (GPT-6.3 Astra) found a proof of the conjecture.
The original proof, however, was extremely
difficult for us to understand.
We then worked together with ChatGPT
to decipher the proof.
In the course of this effort,
we realized, much to our surprise,
that the ideas behind the proof could be developed
into a general framework of functional inequalities.

ChatGPT was also used in the preparation
of the manuscript.
The authors have carefully verified the proofs
and take full responsibility for the contents
of this paper.

We would like to express our sincere gratitude
to all those who have contributed to
the development of systolic geometry.
We are particularly grateful to Gromov and Guth
for posing such a remarkably insightful question.
Without their question, this exploration
by the authors and the machine
would never have begun.

This experience has convinced us that, 
in the age of AI,
a good question is more
important than its answer.

\end{document}